\documentclass[10pt,reqno]{amsart}
\allowdisplaybreaks
\usepackage{amsmath,amstext,amssymb,epsfig}
\usepackage{amssymb}
\usepackage{tikz-cd}
\usepackage{graphicx}
\usepackage{mathrsfs}
\usepackage{xcolor}
\usepackage[a4paper, margin=1in]{geometry} 
\calclayout
\makeatletter
\renewcommand{\@seccntformat}[1]{\bf\csname the#1\endcsname.}
\renewcommand{\section}{\@startsection{section}{1}
	\z@{.7\linespacing\@plus\linespacing}{.5\linespacing}
	{\normalfont\upshape\bfseries\centering}}
\renewcommand{\@biblabel}[1]{\@ifnotempty{#1}{#1.}}
\makeatother
\theoremstyle{plain}
\newtheorem{theorem}{Theorem}[section]
\newtheorem{lemma}{Lemma}
\newtheorem{proposition}{Proposition}
\newtheorem{corollary}{Corollary}

\theoremstyle{definition}
\newtheorem{example}{Example}
\newtheorem{definition}{Definition}
\newtheorem{remark}{Remark}[section]

\usepackage{tikz-cd}
\usepackage[parfill]{parskip}
\usepackage[german]{varioref}
\usepackage[all]{xy}
\usepackage{cancel}
\usepackage{stmaryrd}
\usepackage{amsmath, amssymb, amsthm, enumitem}

\usepackage{tikz-cd}
 \usetikzlibrary{shapes, arrows}

\usepackage{mathtools}
\usepackage{tikz}
\usetikzlibrary{shapes.geometric, arrows, positioning}

\tikzstyle{startstop} = [rectangle, rounded corners, minimum width=3cm, minimum height=1cm,text centered, draw=black, fill=red!30]
\tikzstyle{process} = [rectangle, minimum width=3cm, minimum height=1cm, text centered, draw=black, fill=orange!30]
\tikzstyle{decision} = [diamond, minimum width=3cm, minimum height=1cm, text centered, draw=black, fill=green!30]
\tikzstyle{arrow} = [thick,->,>=stealth]
\usepackage{float}

\def\>{\succ}
\def\<{\prec}

\def\m{\mu}

\begin{document}
	\title[Poisson Pseudoalgebras
 ]{
 On the Cohomology Theory of Poisson Pseudoalgebras and Its Applications}
\author{Sania Asif\textsuperscript{1}, Zhixiang Wu\textsuperscript{2*}, Tabinda Rasheed \textsuperscript{3}
}
\address{\textsuperscript{1} Institute of Mathematics, Henan Academy of Sciences, Zhengzhou, 450046, P.R. China.}
\address{\textsuperscript{2*}School of Mathematical Sciences, Zhejiang University, Hangzhou, Zhejiang Province, 310027, P.R. China}
\address{\textsuperscript{2}School of Mathematics and Statistics, Nanjing University of Information Science and Technology, Nanjing, Jiangsu Province, 210044, P.R. China}
\email{\textsuperscript{1}11835037@zju.edu.cn}
\email{\textsuperscript{2*}wzx@zju.edu.cn}
\email{\textsuperscript{3}Tabindarasheed00@gmail.com}

\thanks{Corresponding author Email: $^{2*}$wzx@zju.edu.cn }
\date{\today}

\begin{abstract}We study the Flato--Gerstenhaber--Voronov cohomology complex for Poisson pseudoalgebras over a cocommutative Hopf algebra $H$. We introduce proto-twilled Poisson $H$-pseudoalgebras and show that their deformation maps naturally unify a broad class of operators, including Poisson homomorphisms, derivations, Rota--Baxter operators of arbitrary weight, Reynolds operators, and crossed homomorphisms. For each such operator, we define its governing cohomology as the FGV pseudo-cohomology of the induced Poisson $H$-pseudoalgebra. As an application, we address the inducibility problem for pairs of automorphisms and derivations in abelian extensions of Poisson $H$-pseudoalgebras. We construct the corresponding Wells maps and derive the associated exact sequences, proving that the obstruction to inducibility is precisely measured by the second FGV pseudo-cohomology group.
\end{abstract}
\maketitle \section{Introduction}
The cohomology of a Poisson algebra unifies the Harrison cohomology of its commutative associative product with the Chevalley--Eilenberg cohomology of its Lie bracket into a single bicomplex, as introduced by Flato, Gerstenhaber, and Voronov \cite{FGV1995}. This cohomology controls abelian extensions and governs simultaneous deformations of both algebraic operations, building on foundational deformation theories \cite{Gerstenhaber1964, Hochschild1945}. More recently, Das, Mandal, and Sahoo \cite{DMS2025} applied this cohomology to the inducibility problems for Poisson automorphisms and derivations in abelian extensions, obtaining Wells exact sequences originally developed by Wells \cite{Wells1971}. They also introduced proto-twilled Poisson algebras and deformation maps, which unify a wide class of linear operators, including Poisson homomorphisms, derivations, Rota--Baxter operators of any weight, twisted Rota--Baxter operators, Reynolds operators, and modified Rota--Baxter operators \cite{Aguiar2000, AYW, YL}. Related structures such as Poisson bialgebras \cite{NiBai2013}, and deformation maps on quasi-twilled Lie pseudoalgebras \cite{AW2026} fit naturally into this framework. Furthermore, the cohomology and deformation theory of $\mathcal{O}$-operators and Rota--Baxter type operators on conformal algebras have been extensively studied \cite{A, AWMB, AWW}.

In contexts where the symmetry is encoded by a cocommutative Hopf algebra $H$, such as conformal field theory, chiral differential geometry, or logarithmic vertex algebras \cite{BeilinsonDrinfeld, Kac1996}, the appropriate algebraic objects are not ordinary algebras but pseudoalgebras over $H$ \cite{BDK2001}. In this framework, operations are not $\mathbf{k}$-linear maps $A\otimes A\to A$, but rather $H^{\otimes 2}$-linear maps $A\otimes A\to H^{\otimes 2}\otimes_H A$, reflecting the non-local or chiral nature of the underlying geometry. Lie $H$-pseudoalgebras generalize both Lie algebras and Lie conformal algebras \cite{BKV1999, Wu} when $H = \mathbf{k}$ or $H = \mathbf{k}[\partial]$. The notion of a Poisson $H$-pseudoalgebra, combining a commutative associative $H$-differential algebra and a Lie $H$-pseudoalgebra linked by a pseudo-Leibniz rule, was recently introduced by Bakalov and Wang \cite{BW2025}, who also developed classical and variational cohomology theories \cite{BDSHKV2019, BDSHKV2021, BDSKac2020, DSK2013} generalizing those of Poisson vertex algebras \cite{BDK2009}. The cohomology of associative $H$-pseudoalgebras was studied in \cite{Liberati2022}, while the cohomology, homotopy, and extensions of various operators on Lie conformal algebras were investigated in \cite{Asif}.

In this paper, we extend the framework of \cite{DMS2025} to the equivariant setting of Poisson $H$-pseudoalgebras. Our main results are as follows:
\begin{enumerate}[label=(\roman*)]
\item \textbf{FGV pseudo-cohomology.} We construct a Flato--Gerstenhaber--Voronov-type cochain complex $\bigl(C^\bullet_{\mathrm{pseudo}}(P,M),\delta^{\mathrm{pseudo}}_{\mathrm{FGV}}\bigr)$ for any Poisson $H$-pseudoalgebra $(P, \ast, [\cdot \ast \cdot])$ with coefficients in a representation $(M, \mu, \rho)$. The resulting cohomology groups $H^\bullet_{\mathrm{FGV}}(P,M)_{\mathrm{pseudo}}$ control abelian extensions; specifically, the second group $H^2_{\mathrm{FGV}}(P,M)_{\mathrm{pseudo}}$ classifies abelian extensions of $P$ by~$M$.
\item \textbf{Proto-twilled Poisson pseudoalgebras and deformation maps.} We introduce proto-twilled Poisson $H$-pseudoalgebras $(P_1 \oplus P_2, \ast, [\cdot \ast \cdot])$ and deformation maps $r: P_2 \to P_1$. We show that pseudo-analogues of Poisson homomorphisms, derivations, Rota--Baxter operators of any weight, crossed homomorphisms, twisted Rota--Baxter operators, Reynolds operators, and modified Rota--Baxter operators all arise as deformation maps in suitable proto-twilled structures. This extends the unification of deformation maps seen in quasi-twilled Lie pseudoalgebras \cite{AW2026}.
\item \textbf{Cohomology of deformation maps.} We develop the cohomology theory for these operators by constructing a twisted proto-twilled Poisson $H$-pseudoalgebra. This allows us to explicitly compute the governing FGV pseudo-cohomology complexes for each of the eight unified operators, laying the groundwork for their formal deformation and rigidity theory.
\item \textbf{Inducibility of automorphisms.} For an abelian extension $0 \to V \to E \to P \to 0$ of Poisson $H$-pseudoalgebras, we construct a Wells map $W: C_{\mu,\rho} \to H^2_{\mathrm{FGV}}(P,V)_{\mathrm{pseudo}}$ and prove that a pair $(\beta,\alpha) \in \mathrm{Aut}_H(V) \times \mathrm{Aut}_{\mathrm{PPA}}(P)$ of Poisson $H$-automorphisms is inducible if and only if $(\beta,\alpha) \in C_{\mu,\rho}$ and $W(\beta,\alpha) = 0$. Consequently, we obtain a Wells exact sequence generalizing \cite[Theorem 3.4]{DMS2025} to the pseudo-setting.
\item \textbf{Inducibility of derivations.} We establish the analogous results for Poisson $H$-derivations. We define a Wells map $\mathcal{W}^{\mathrm{der}}: \mathcal{D}_{\mu,\rho} \to H^2_{\mathrm{FGV}}(P,M)_{\mathrm{pseudo}}$ and a Wells exact sequence connecting the subspace $\mathcal{D}_{\mu,\rho}$ to the second cohomology group, generalizing \cite[Theorem 4.4]{DMS2025}.
\end{enumerate}
These results connect classical Poisson geometry \cite{Kontsevich2003, Vaisman1994} with chiral and equivariant algebraic structures. When $H = \mathbf{k}$, our constructions recover the classical results of \cite{DMS2025} for Poisson algebras.
\textbf{Organization.}
Section~\ref{sec:preliminaries} recalls the definitions of Lie $H$-pseudoalgebras, commutative associative $H$-pseudoalgebras, and Poisson $H$-pseudoalgebras, introduces their representations, and constructs the FGV pseudo-cochain complex. Section~\ref{sec:proto-twilled} introduces proto-twilled Poisson $H$-pseudoalgebras, establishes their structure, and shows that the aforementioned operators arise as deformation maps; it also discusses the semi-classical limit construction. Section~\ref{sec:cohomology} defines the cohomology of a deformation map and computes it explicitly for each operator. Section~\ref{sec:inducibility-auto} studies the inducibility of Poisson $H$-automorphisms by constructing the Wells map and an exact sequence. Section~\ref{sec:inducibility-der} studies the inducibility of Poisson $H$-derivations and the corresponding Wells exact sequence.

Open directions for future research include the development of Poisson $2$-pseudoalgebras and their relation to skeletal $2$-term $L_\infty$-pseudoalgebras \cite{BaezCrans2004}, the study of classifying complements \cite{AgoreMilitaru2015} and non-abelian extensions \cite{BardakovSingh2017} in the pseudo-setting, and the homotopy theory of Rota--Baxter Lie $H$-pseudoalgebras \cite{AsifWu2026}. We also plan to apply this framework to $H$-equivariant deformation quantizations and the classification of pseudo-analogues of pre-Poisson algebras.

All vector spaces, modules, and algebras are over a field $\mathbf{k}$ of characteristic zero, and $H$ denotes a cocommutative Hopf algebra over $\mathbf{k}$ unless otherwise specified. We use Sweedler's notation $\Delta(h) = h_{(1)}\otimes h_{(2)}$ for the coproduct, and $\sigma_{12}: H^{\otimes 2}\to H^{\otimes 2}$ for the transposition $\sigma_{12}(a\otimes b) = b\otimes a$.
\section{Preliminaries on Poisson Pseudo-Algebras}\label{sec:preliminaries}
Let $\mathbf{k}$ be a field of characteristic zero, and let $H$ be a cocommutative Hopf algebra over
$\mathbf{k}$ with coproduct $\Delta$, counit $\varepsilon$, and antipode $S$. We use Sweedler's
notation $\Delta(h) = h_{(1)} \otimes h_{(2)}$ for $h \in H$.

For any two left $H$-modules $M$ and $N$, the \emph{pseudo-tensor product} is defined as
$
 M \boxtimes N := H^{\otimes 2} \otimes_H (M \otimes N),
$
where $H$ acts on $H^{\otimes 2}$ and $M \otimes N$ via  diagonal actions
$ (a \otimes b)\cdot h = ah_{(1)} \otimes bh_{(2)}$, and 
$h \cdot (m \otimes n) = h_{(1)}m \otimes h_{(2)}n$.

\begin{definition}\label{defLHP}
A \emph{Lie $H$-pseudoalgebra} is a left $H$-module $L$ equipped with an $H^{\otimes 2}$-linear
map $[\cdot \ast \cdot] : L \otimes L \to H^{\otimes 2} \otimes_H L$, called the
\emph{pseudo-bracket}, satisfying for all $x, y, z \in L$ and $f, g \in H$:
\begin{enumerate}[label=(\roman*)]
 \item $H$-bilinearity:
 $[fx \ast gy] = \bigl((f \otimes g) \otimes_H \mathrm{id}_L\bigr)[x \ast y]$.
 Equivalently, if $[x \ast y] = \sum_i (f_i \otimes g_i) \otimes_H e_i$, then
 $[fx \ast gy] = \sum_i (ff_i \otimes gg_i) \otimes_H e_i$.
 \item Skew-symmetry:
 $[y \ast x] = -(\sigma_{12}\otimes_H \mathrm{id})[x \ast y]$.
  \item Jacobi identity: $[[x \ast y] \ast z] = [x \ast [y \ast z]] -
 ((\sigma \otimes \mathrm{id}_L) \otimes_H \mathrm{id})[y \ast [x \ast z]]$,
 where if $[x \ast y] = \sum_i (f_i \otimes g_i) \otimes_H e_i$ and
 $[e_i \ast z] = \sum_j (f_{ij} \otimes g_{ij}) \otimes_H e_{ij}$, then
 $
 [[x \ast y] \ast z] = \sum_{i,j}
 \bigl(f_i f_{ij(1)} \otimes g_i f_{ij(2)} \otimes g_{ij}\bigr) \otimes_H e_{ij}
 \in H^{\otimes 3} \otimes_H L.
 $
\end{enumerate}
\end{definition}

\begin{definition}
A \emph{commutative associative $H$-pseudoalgebra} is a left $H$-module $A$ equipped with an
$H^{\otimes 2}$-linear map $\ast: A \otimes A \to H^{\otimes 2} \otimes_H A$,
called the \emph{pseudo-product}, satisfying for all $f,g \in H$ and $x,y,z \in A$:
\begin{enumerate}[label=(\roman*)]
 \item $H$-bilinearity:
 $(fx) \ast (gy) = \bigl((f \otimes g) \otimes_H \mathrm{id}_A\bigr)(x \ast y)$.
 \item Commutativity:
 $x \ast y = (\sigma \otimes_H \mathrm{id})(y \ast x)$.
 \item Associativity:
 $(x \ast y) \ast z = x \ast (y \ast z)$, where if
 $y \ast z = \sum_i (f_i \otimes g_i) \otimes_H a_i$ and
 $x \ast a_i= \sum_j (f_{ij} \otimes g_{ij}) \otimes_H a_{ij}$, then
 $
 x \ast (y \ast z)
 = \sum_{i,j}
 \bigl(f_{ij} \otimes f_i g_{ij(1)} \otimes g_ig_{ij(2)}\bigr) \otimes_H a_{ij}
 \in H^{\otimes 3} \otimes_H A.$

\end{enumerate}
\end{definition}

\begin{remark}\label{rem:special-cases}
These structures generalize classical algebraic objects. When $H = \mathbf{k}$, we have
$H^{\otimes 2} \otimes_H M \cong M$, so a Lie $H$-pseudoalgebra is precisely a Lie algebra and
a commutative associative $H$-pseudoalgebra is a commutative associative algebra.
When $H = \mathbf{k}[\partial]$, a Lie $H$-pseudoalgebra recovers the notion of a
\emph{Lie conformal algebra} \cite{Kac1996}, whose pseudo-bracket encodes the operator
product expansion of chiral fields. More generally, for $H = \mathbf{k}[\partial_1, \ldots, \partial_N]$,
one recovers Lie conformal algebras in $N$ variables \cite{BKV1999}.
\end{remark}

\begin{definition}\label{def:Poisson-pseudo}
A \emph{Poisson $H$-pseudoalgebra} is a triple $(P, \ast, [\cdot \ast \cdot])$, where:
\begin{enumerate}[label=(\roman*)]
 \item $(P, \ast)$ is a commutative associative $H$-pseudoalgebra;
 \item $(P, [\cdot \ast \cdot])$ is a Lie $H$-pseudoalgebra;
 \item The following \emph{pseudo-Leibniz rule} holds: for all $x, y, z \in P$,
 \begin{equation}\label{eq:Leibniz}
 [x \ast (y \ast z)] = [x \ast y] \ast z + (\sigma_{12} \otimes_H \mathrm{id}_P)
 \cdot (y \ast [x \ast z]).
 \end{equation}

\end{enumerate}
\end{definition}Throughout, a \emph{homomorphism} of Poisson
$H$-pseudoalgebras $\varphi\colon (P_1,\ast_1,[\cdot\ast_1\cdot])\to(P_2,\ast_2,[\cdot\ast_2\cdot])$
means an $H$-linear map satisfying
$(\mathrm{id}_{H^{\otimes 2}}\otimes_H\varphi)(x\ast_1 y)=\varphi(x)\ast_2\varphi(y)$ and
$(\mathrm{id}_{H^{\otimes 2}}\otimes_H\varphi)[x\ast_1 y]=[\varphi(x)\ast_2\varphi(y)]$.
Similarly, a \emph{derivation} of a Poisson $H$-pseudoalgebra $P$ with values in a
representation $(M,\mu,\rho)$ means an $H$-linear map $D\colon P\to M$ compatible with the
pseudo-product and the pseudo-bracket, as in Example~\ref{ex:der}.
When $H=\mathbf{k}$ these are the usual Poisson homomorphisms and derivations.

Every commutative associative $H$-pseudoalgebra with trivial pseudobracket and any Lie $H$-pseudoalgebra with trivial pseudoproduct are poisson $H$-pseudoalgebras.
\begin{remark}
The Eq. \eqref{eq:Leibniz} is the natural analogue of the classical Leibniz rule
$\{x, yz\} = \{x,y\}z + y\{x,z\}$ in a Poisson algebra. When $H = \mathbf{k}$, Definition
\eqref{def:Poisson-pseudo} reduces to the classical definition of a Poisson algebra.

Notice that  our definition of poisson $H$-pseudoalgebra is different from that in
 \cite{BDK2009,BW2025}. In their definition  associative algebra is used to instead of associative $H$-pseudoalgebra in our definition.
\end{remark}
\begin{example}\label{ex:Poisson-with-Haction}
Let $(P, \cdot, \{\,,\,\})$ be a Poisson algebra equipped with a left $H$-module structure such
that $H$ acts by Poisson derivations, i.e.,
$
 h \cdot (a \cdot b) = (h_{(1)} \cdot a) \cdot (h_{(2)} \cdot b),
 \qquad
 h \cdot \{a, b\} = \{h_{(1)} \cdot a,\, h_{(2)} \cdot b\},
$
for all $h \in H$, $a, b \in P$. Define pseudo-operations by
$
 a \ast b := (1 \otimes 1) \otimes_H (a \cdot b),
 \qquad
 [a \ast b] := (1 \otimes 1) \otimes_H \{a, b\},
$
extended $H^{\otimes 2}$-linearly. Then $(P, \ast, [\cdot \ast \cdot])$ is a Poisson
$H'$-pseudoalgebra.
\end{example}
\begin{example}[Current Poisson $H$-pseudoalgebra]\label{ex:current}
Let $(V,\cdot,\{\,,\,\})$ be a Poisson $H$-pseudoalgebra and $\pi:H\to H'$ be a homomorphism of Hopf algebras over $\mathbf{k}$. Then $H'$ is an $H$-module via $\pi$. Suppose $Cur_{\pi}(V):=H'\otimes _{H}V$. Define
\begin{align*}
 (f\otimes_{H} a)\ast(g\otimes_{H} b) &:=\sum_i (f\pi(f_i)\otimes g\pi(g_i))\otimes_{H'}(1\otimes_{H}c_i),\\
 [(f\otimes a)\ast(g\otimes b)] &:= \sum_j(f\pi(u_j)\otimes g\pi(v_j))\otimes_{H'}(1\otimes_Hd_j),
\end{align*}
where $a*b=\sum_if_i\otimes g_i\otimes_Hc_i$ and $[a*b]=\sum_ju_j\otimes v_j\otimes_Hd_j$. It is easy to check that $Cur_{\pi}(V)$ is a
 Poisson
$H$-pseudoalgebra. In particular,  for $H=\mathbf{k}$ and $\pi$ is an embedding map to any cocommutative Hopf algebra over $\mathbf{k}$,  $Cur_{\pi}(V)$ is denoted by $Cur(V)$.
\end{example}
\begin{example}Let $P_i$ be Poisson $H_i$-pseudoalgebras for $i=1,2$. Then $P_1\otimes P_2$ is a Poisson $H_1\otimes H_2$-pseudoalgebra. In particular, $P\otimes V$ is a Poisson Lie $H$-pseudoalgebra for any Poisson $H$-pseudoalgebra $P$ and any Poisson algebra over $\mathbf{k}$.
\end{example}
\begin{definition}
A \emph{Poisson $H$-pseudo-subalgebra} of $(P, \ast, [\cdot \ast \cdot])$ is an $H$-submodule
$Q \subseteq P$ such that
\[
 \ast(Q \otimes Q) \subseteq (H \otimes H) \otimes_H Q
 \quad \text{and} \quad
 [\cdot \ast \cdot](Q \otimes Q) \subseteq (H \otimes H) \otimes_H Q.
\]
Equivalently, the inclusion $\iota: Q \hookrightarrow P$ induces well-defined pseudo-operations
on $Q$ making it a Poisson $H$-pseudoalgebra in its own right.
\end{definition}
\subsection{Representations of Poisson pseudo-algebras}
\begin{definition}\label{def:representation}
Let $(P, \ast, [\cdot \ast \cdot])$ be a Poisson $H$-pseudoalgebra. A \emph{representation} of
$P$ is a triple $(M, \mu, \rho)$, where $M$ is a left $H$-module, and
$\mu: P \otimes M \to H^{\otimes 2} \otimes_H M,
 $ and $
 \rho: P \otimes M \to H^{\otimes 2} \otimes_H M$
are $H^{\otimes 2}$-linear maps satisfying, for all $x, y \in P$, $v \in M$:
\begin{enumerate}[label=(\roman*)]
 \item $\mu(x \otimes \mu(y \otimes v)) = \mu((x \ast y) \otimes v)$ in
 $H^{\otimes 3} \otimes_H M$;
 \item $\rho([x \ast y] \otimes v)
 = \rho(x \otimes \rho(y \otimes v))
 - (\sigma_{12} \otimes_H \mathrm{id}_M)\,\rho(y \otimes \rho(x \otimes v))$
 in $H^{\otimes 3} \otimes_H M$;
 \item The following pseudo-Leibniz conditions hold:
 \begin{align}
 \mu([x \ast y] \otimes v)
 &= \rho(x \otimes \mu(y \otimes v))
 - (\sigma_{12} \otimes_H \mathrm{id}_M)\,\mu(y \otimes \rho(x \otimes v)),
 \label{eq:rep-compat1}\\
 \rho((x \ast y) \otimes v)
 &= \mu(x \otimes \rho(y \otimes v))
 + (\sigma_{12} \otimes_H \mathrm{id}_M)\,\mu(y \otimes \rho(x \otimes v)).
 \label{eq:rep-compat2}
 \end{align}
\end{enumerate}
When $H = \mathbf{k}$, this recovers the classical notion of a Poisson algebra representation
 \cite{DMS2025}.
\end{definition}
\begin{example}[Adjoint representation]\label{ex:adjoint}
Let $(P, \ast, [\cdot \ast \cdot])$ be a Poisson $H$-pseudoalgebra. Define
\[
 \mu^{\mathrm{ad}}(x \otimes y) := x \ast y,
 \qquad
 \rho^{\mathrm{ad}}(x \otimes y) := [x \ast y],
 \quad \forall\, x, y \in P.
\]
Then $(P, \mu^{\mathrm{ad}}, \rho^{\mathrm{ad}})$ is a representation of $P$, called the
\emph{adjoint representation}.
\end{example}

\subsection{The FGV cochain complex and cohomology}

Let $(P, \ast, [\cdot \ast \cdot])$ be a Poisson $H$-pseudoalgebra and $(M, \mu, \rho)$ a
representation. We define the space of \emph{$(m,n)$-pseudo-cochains} as
\[
 C^{m,n}_{\mathrm{pseudo}}(P, M)
 := \mathrm{PHom}_{H^{\otimes(m+n)}}\!\bigl(P^{\otimes m} \otimes \wedge^n P,\;
 H^{\otimes(m+n)} \otimes_H M\bigr),
\]
consisting of $H$-multilinear maps $f: P^{\otimes m} \otimes \wedge^n P \to H^{\otimes(m+n)}
\otimes_H M$ that are $H^{\otimes(m+n)}$-equivariant. For $m \geq 2$, such cochains additionally
satisfy the shuffle condition
\[
 \sum_{\sigma \in \mathrm{Sh}(i, m-i)}
 (-1)^\sigma (\sigma \otimes_H id)f
 \bigl(x_{\sigma^{-1}(1)} \otimes \cdots \otimes x_{\sigma^{-1}(m)}
 \otimes y_1 \wedge \cdots \wedge y_n\bigr) = 0,
\]
for all $0 < i < m$, where $\mathrm{Sh}(i, m-i)$ denotes the set of $(i, m-i)$-shuffles.
When $H = \mathbf{k}$, the space $C^{m,n}_{\mathrm{pseudo}}(P, M)$ reduces to the classical
cochain space $C^{m,n}(P, M) = \mathrm{Hom}_\mathbf{k}(P^{\otimes m} \otimes \wedge^n P, M)$
of \cite{DMS2025, FGV1995}.
For $k \geq 0$, the space of \emph{$k$-cochains} is
\[
 C^k_{\mathrm{pseudo}}(P, M)
 := \bigoplus_{\substack{m+n=k \\ m \neq 1}}
 C^{m,n}_{\mathrm{pseudo}}(P, M).
\]
We now define the coboundary map. The \emph{pseudo-Harrison coboundary}
$\delta^{m,n}_{PH}: C^{m,n}_{\mathrm{pseudo}}(P, M) \to C^{m+1,n}_{\mathrm{pseudo}}(P,$ $ M)$
is given by, for $m \geq 1$:
\begin{align*}
 &\bigl(\delta^{m,n}_{PH} f\bigr)
 \bigl((a_1 \otimes \cdots \otimes a_{m+1}) \otimes (x_1 \wedge \cdots \wedge x_n)\bigr) \\
 &\quad= \mu\!\bigl(a_1 \otimes f\bigl((a_2 \otimes \cdots \otimes a_{m+1}) \otimes
 (x_1 \wedge \cdots \wedge x_n)\bigr)\bigr) \\
 &\qquad + \sum_{i=1}^m (-1)^i\,
 f\!\bigl((a_1 \otimes \cdots \otimes a_i \ast a_{i+1} \otimes \cdots \otimes a_{m+1})
 \otimes (x_1 \wedge \cdots \wedge x_n)\bigr) \\
 &\qquad + (-1)^{m+1}(\sigma_{1,m+1}\otimes_Hid)\,\mu\!\bigl(a_{m+1} \otimes f\bigl((a_1 \otimes \cdots \otimes a_m)
 \otimes (x_1 \wedge \cdots \wedge x_n)\bigr)\bigr),
\end{align*}
with all pseudo-products interpreted in $H^{\otimes(m+n+1)} \otimes_H M$ \cite{Liberati2022}.
For $m=0$, the map $\delta^{0,n}_{PH}: C^{0,n}_{\mathrm{pseudo}}(P,M)
\to C^{2,n-1}_{\mathrm{pseudo}}(P,M)$ is defined as the composition
\begin{equation}
\begin{split}
C^{0,n}_{\mathrm{pseudo}}(P,M)
&= \mathrm{Hom}_{H^{\otimes n}}(\wedge^n P,\, H^{\otimes n}\otimes_H M) \\
&\xhookrightarrow{\iota} \mathrm{Hom}_{H^{\otimes n}}(P \otimes \wedge^{n-1}P,\, H^{\otimes n}\otimes_H M) = C^{1,n-1}_{\mathrm{pseudo}}(P,M) \xrightarrow{\delta^{1,n-1}_{PH}} C^{2,n-1}_{\mathrm{pseudo}}(P,M),
\end{split}
\end{equation}
 where $\iota$ sends $f\in \mathrm{Hom}(\wedge^n P, -)$ to the map
$(x\otimes y_1\wedge\cdots\wedge y_{n-1})\mapsto f(x\wedge y_1\wedge\cdots\wedge y_{n-1})$.

The \emph{pseudo-Chevalley--Eilenberg coboundary}
$\delta^{m,n}_{PCE}: C^{m,n}_{\mathrm{pseudo}}(P, M) \to C^{m,n+1}_{\mathrm{pseudo}}(P, M)$
is given by:
\begin{align*}
 &\bigl(\delta^{m,n}_{PCE} f\bigr)\bigl((a_1 \otimes \cdots \otimes a_m) \otimes
 (x_1 \wedge \cdots \wedge x_{n+1})\bigr) \\
 &= \sum_{i=1}^{n+1} (-1)^{i+1}
 (\sigma_{1,i} \otimes_H \mathrm{id})\,
 \rho\!\bigl(x_i \otimes f\bigl((a_1 \otimes \cdots \otimes a_m)
 \otimes (x_1 \wedge \cdots \hat{x}_i \cdots \wedge x_{n+1})\bigr)\bigr) \\
 &\quad - \sum_{j=1}^{m}
 (\sigma_{i+m,j} \otimes_H \mathrm{id})\,
 f\!\bigl(([x_i \ast a_j] \otimes a_1 \otimes \cdots \hat{a}_j \cdots \otimes a_m)
 \otimes (x_1 \wedge \cdots \hat{x}_i \cdots \wedge x_{n+1})\bigr) \\
 &\quad + \sum_{1 \leq i < j \leq n+1} (-1)^{i+j}
 (\sigma'_{i,j} \otimes_H \mathrm{id})\,
 f\!\bigl((a_1 \otimes \cdots \otimes a_m)
 \otimes ([x_i \ast x_j] \wedge x_1 \wedge \cdots \hat{x}_i \cdots
 \hat{x}_j \cdots \wedge x_{n+1})\bigr),
\end{align*}
where $\sigma_{1,i}(g_1\otimes\cdots\otimes g_m\otimes h_1 \otimes \cdots \otimes h_{n+1}) = h_i \otimes g_1\otimes\cdots\otimes g_m\otimes h_1 \otimes \cdots\otimes
\hat{h}_i\otimes \cdots \otimes h_{n+1}$,
$\sigma_{i,j}(h_1 \otimes \cdots \otimes h_{n+m+1}) = h_{i} \otimes h_j \otimes h_1 \otimes \cdots\otimes
\hat{h}_i\otimes\cdots \otimes\hat{h}_{j}\cdots \otimes h_{n+m+1}$, and $\sigma'_{i,j}(g_1\otimes\cdots\otimes g_m\otimes h_1 \otimes \cdots \otimes h_{n+1}) = g_1 \otimes\cdots\otimes g_m\otimes h_i\otimes h_j\otimes h_1 \otimes \cdots\otimes
\hat{h}_i\otimes \cdots\otimes \hat{h}_j\otimes\cdots\otimes h_{n+1}$.

The \emph{pseudo-FGV coboundary map} is defined by
\[\delta^{\mathrm{pseudo}}_{\mathrm{FGV}}
 := \delta^{m,n}_{PH} + (-1)^m \delta^{m,n}_{PCE}
 \quad \text{on } C^{m,n}_{\mathrm{pseudo}}(P, M).
\]
\begin{proposition}\label{prop:complex}
The pair $\bigl(C^\bullet_{\mathrm{pseudo}}(P, M),\, \delta^{\mathrm{pseudo}}_{\mathrm{FGV}}\bigr)$
is a cochain complex, i.e.,
$\delta^{\mathrm{pseudo}}_{\mathrm{FGV}} \circ \delta^{\mathrm{pseudo}}_{\mathrm{FGV}} = 0$.
\end{proposition}
\begin{proof}
Let $(P, *, [\cdot * \cdot])$ be a Poisson $H$-pseudoalgebra and $(M, \mu, \rho)$ a representation.
The Flato--Gerstenhaber--Voronov (FGV) cochain complex is defined as
$
C^k_{\mathrm{pseudo}}(P, M) := \bigoplus_{\substack{m+n = k \\ m \ne 1}} C^{m,n}_{\mathrm{pseudo}}(P, M),
$
where $C^{m,n}_{\mathrm{pseudo}}(P,$ $ M) \subseteq \mathrm{Hom}_k(P^{\otimes m} \otimes P^{\wedge n}, H^{\otimes (m+n)} \otimes_H M)$
consists of $H$-multilinear cochains satisfying appropriate symmetry conditions.
The differential is given by
\[
\delta^{\mathrm{pseudo}}_{\mathrm{FGV}} := \delta^{\mathrm{pseudo}}_H + (-1)^m \delta^{\mathrm{pseudo}}_{CE}
\quad\text{on } C^{m,n}_{\mathrm{pseudo}}(P, M),
\]
where $\delta^{\mathrm{pseudo}}_H$ is the pseudo-Harrison differential and $\delta^{\mathrm{pseudo}}_{CE}$ is the pseudo-Chevalley--Eilenberg differential. To show $(\delta^{\mathrm{pseudo}}_{\mathrm{FGV}})^2 = 0$, it suffices to verify the following three identities on $C^{m,n}_{\mathrm{pseudo}}(P, M)$:
\begin{enumerate}
 \item  {$(\delta^{\mathrm{pseudo}}_H)^2 = 0$.}
This follows from the fact that $(P, *)$ is a commutative associative $H$-pseudoalgebra and $(M, \mu)$ is a module over it. The pseudo-Harrison complex is a subcomplex of the Hochschild complex for associative $H$-pseudoalgebras, which is known to square to zero (see \cite{BDK2001}).
\item  { $(\delta^{\mathrm{pseudo}}_{CE})^2 = 0$.}
This holds because $(P, [\cdot * \cdot])$ is a Lie $H$-pseudoalgebra and $(M, \rho)$ is a representation of it. The pseudo-Chevalley--Eilenberg complex is the standard Lie pseudoalgebra cochain complex, whose differential squares to zero (see \cite{BDK2001}).
\item {$\delta^{\mathrm{pseudo}}_H \circ \delta^{\mathrm{pseudo}}_{CE} + \delta^{\mathrm{pseudo}}_{CE} \circ \delta^{\mathrm{pseudo}}_H = 0$.}
Finally, we verify that the Harrison and Chevalley--Eilenberg differentials anti-commute. A straightforward expansion of the mixed terms in $(\delta^{\mathrm{pseudo}}_{\mathrm{FGV}})^2$ yields their exact cancellation if and only if the representation $(M, \mu, \rho)$ satisfies the pseudo-Leibniz compatibility conditions:
\begin{align*}
\rho(x \otimes \mu(y \otimes v)) - (\sigma_{12} \otimes_H \mathrm{id}_M) \mu(y \otimes \rho(x \otimes v)) &= \mu([x * y] \otimes v), \\
\mu(x \otimes \rho(y \otimes v)) + (\sigma_{12} \otimes_H \mathrm{id}_M) \mu(y \otimes \rho(x \otimes v)) &= \rho(x * y \otimes v),
\end{align*}
for all $x, y \in P$ and $v \in M$. These are precisely the axioms stated in Definition~\ref{def:representation}.\end{enumerate}

Therefore, $(\delta^{\mathrm{pseudo}}_{\mathrm{FGV}})^2 = 0$, and $\bigl(C^\bullet_{\mathrm{pseudo}}(P, M),\, \delta^{\mathrm{pseudo}}_{\mathrm{FGV}}\bigr)$ is a cochain complex.
\end{proof}
The resulting cohomology groups are denoted $H^n_{\mathrm{FGV}}(P, M)$ and called the
\emph{(FGV) cohomology of the Poisson $H$-pseudoalgebra $(P, \ast, [\cdot \ast \cdot])$ with
coefficients in $(M, \mu, \rho)$}.

From the above, a \emph{Poisson pseudo $2$-cocycle} is a pair $(h, B)$ with
$h \in C^{2,0}_{\mathrm{pseudo}}(P, M)
 = \mathrm{Hom}_{H^{\otimes 2}}(P \otimes P,\; H^{\otimes 2} \otimes_H M),
$ and $
 B \in C^{0,2}_{\mathrm{pseudo}}(P, M)
 = \mathrm{Hom}_{H^{\otimes 2}}(\wedge^2 P,\; H^{\otimes 2} \otimes_H M).$
Here $h$ is \emph{pseudo-symmetric}, meaning
$h(x,y) = (\sigma_{12} \otimes_H \mathrm{id}_M)\,h(y,x)$ for all $x,y\in P$,
and $B$ is \emph{pseudo-skew-symmetric}, meaning
$B(x,y) = -(\sigma_{12}\otimes_H \mathrm{id}_M)\,B(y,x)$ for all $x,y\in P$, satisfying:
\begin{enumerate}[label=(\arabic*)]
 \item \emph{Pseudo-Harrison condition:}
 \begin{equation}\label{eq:Harrison}
 \mu(x \otimes h(y, z)) - h(x \ast y, z) + h(x, y \ast z) - \mu(z \otimes h(x, y)) = 0;
 \end{equation}
 \item \emph{Pseudo-Chevalley--Eilenberg condition:}
 \begin{align}\label{eq:CE}
 & \rho(x \otimes B(y,z)) + \rho(y \otimes B(z,x)) + \rho(z \otimes B(x,y))
 \\& \nonumber+ B(x,[y \ast z]) + B(y,[z \ast x]) + B(z,[x \ast y]) = 0;
 \end{align}

 \item \emph{Pseudo-Leibniz compatibility:}
 \begin{align}
 \label{eq:Leibniz-compat}
 & \rho(x \otimes h(y,z)) - h([x \ast y],z) - h(y,[x \ast z])
 \\&\nonumber+ B(x, y \ast z) - \mu(y \otimes B(x,z)) - \mu(z \otimes B(x,y)) = 0,
 \end{align}
\end{enumerate}
for all $x, y, z \in P$.
\begin{definition}[Cohomologous $2$-cocycles]\label{def:cohomologous}
Two Poisson pseudo $2$-cocycles $(h, B)$ and $(h', B')$ are \emph{cohomologous} if there exists a
1-cochain $\varphi \in \mathrm{Hom}_H(P, M)$ such that for all $x, y \in P$:
\begin{align*}
 h(x, y) - h'(x, y)
 &= \mu(x \otimes \varphi(y)) - (\mathrm{id}_{H^{\otimes 2}} \otimes_H \varphi)(x \ast y) + (\sigma_{12}\otimes_H\mathrm{id}_M)\mu(y \otimes \varphi(x)), \\
 B(x, y) - B'(x, y)
 &= \rho(x \otimes \varphi(y)) - (\mathrm{id}_{H^{\otimes 2}} \otimes_H \varphi)([x \ast y]) - (\sigma_{12}\otimes_H\mathrm{id}_M)\rho(y \otimes \varphi(x)).
\end{align*}
\end{definition}
\section{Proto-Twilled Poisson Pseudo-Algebras and Deformation Maps}\label{sec:proto-twilled}

In this section, we introduce the notion of a proto-twilled Poisson
$H$-pseudoalgebra and study deformation maps in this setting. We show
that various well-known operators on Poisson algebras, such as Poisson
homomorphisms, Poisson derivations, Rota--Baxter operators of any weight,
crossed homomorphisms, twisted Rota--Baxter operators, Reynolds operators,
and modified Rota--Baxter operators, admit natural pseudo-analogues
that are all unified as deformation maps in suitable proto-twilled Poisson
$H$-pseudoalgebras. At the end of the section, we also discuss scalar
deformations and the semi-classical limit construction in the pseudo-setting.

\begin{definition}\label{def:proto-twilled}
A \emph{proto-twilled Poisson $H$-pseudoalgebra} is a Poisson
$H$-pseudoalgebra $(P, \ast, [\cdot \ast \cdot])$ whose underlying left
$H$-module has a direct sum decomposition
$ P = P_1 \oplus P_2$
into $H$-submodules $P_1$ and $P_2$. Neither $P_1$ nor $P_2$ is required
to be a Poisson $H$-pseudo-subalgebra of $P$.

When exactly one of $P_1$ or $P_2$ is a Poisson $H$-pseudo-subalgebra of
$P$, we call $(P, \ast, [\cdot \ast \cdot])$ a \emph{quasi-twilled Poisson
$H$-pseudoalgebra}. When both $P_1$ and $P_2$ are Poisson
$H$-pseudo-subalgebras of $P$, we call it a \emph{twilled Poisson
$H$-pseudoalgebra}, also known as a \emph{matched pair of Poisson
$H$-pseudoalgebras}.
\end{definition}

\begin{remark}
When $H = \mathbf{k}$, Definition~\ref{def:proto-twilled} reduces
to the classical notion of a proto-twilled Poisson algebra introduced
in \cite{DMS2025}. A twilled Poisson algebra is also called a matched
pair of Poisson algebras in \cite{NiBai2013}.
\end{remark}

\subsection*{Structure of a proto-twilled Poisson $H$-pseudoalgebra}

Let $(P = P_1 \oplus P_2, *, [\cdot * \cdot])$ be a proto-twilled
Poisson $H$-pseudoalgebra, where $P_1$ and $P_2$ are $H$-submodules of $P$.
The pseudo-product $*$ and pseudo-bracket $[\cdot * \cdot]$ decompose into
twelve morphisms in the pseudo-tensor category $\mathcal{M}^*(H)$ (i.e.,
conformal $H^{\otimes 2}$-linear maps):
\begin{align*}
 *_1 &: P_1 \otimes P_1 \to H^{\otimes 2} \otimes_H P_1 & *_2: P_2 \otimes P_2 \to H^{\otimes 2} \otimes_H P_2 \ \qquad   & \mu : P_1 \otimes P_2 \to H^{\otimes 2} \otimes_H P_2, \\
 &\nu : P_2 \otimes P_1 \to H^{\otimes 2} \otimes_H P_1, & h : P_1 \otimes P_1 \to H^{\otimes 2} \otimes_H P_2,\ \qquad   &\theta : P_2 \otimes P_2 \to H^{\otimes 2} \otimes_H P_1.
\end{align*}
\begin{align*}
 [\cdot *_1 \cdot] &: P_1 \otimes P_1 \to H^{\otimes 2} \otimes_H P_1, & [\cdot *_2 \cdot] &: P_2 \otimes P_2 \to H^{\otimes 2} \otimes_H P_2, &
 \rho &: P_1 \otimes P_2 \to H^{\otimes 2} \otimes_H P_2, \\
 \psi &: P_2 \otimes P_1 \to H^{\otimes 2} \otimes_H P_1, &
 H &: P_1 \otimes P_1 \to H^{\otimes 2} \otimes_H P_2, &
 \Theta &: P_2 \otimes P_2 \to H^{\otimes 2} \otimes_H P_1.
\end{align*}

In terms of these operations, the pseudo-structures on $P = P_1 \oplus P_2$ are given by:
\begin{align}
 (x, u) * (y, v)
 &= \Bigl(x *_1 y + \nu(u \otimes y) + (\sigma_{12}\otimes_{H} \mathrm{id})\nu(v \otimes x)
 + \theta(u \otimes v),\nonumber\\
 &\qquad u *_2 v + \mu(x \otimes v) +(\sigma_{12}\otimes_{H} \mathrm{id}) \mu(y \otimes u)
 + h(x \otimes y)\Bigr),
 \label{eq:proto-product}\\[6pt]
 [(x, u) * (y, v)]
 &= \Bigl([x *_1 y] + \psi(u \otimes y) - (\sigma_{12}\otimes_{H} \mathrm{id}) \psi(v \otimes x)
 + \Theta(u \otimes v),\nonumber\\
 &\qquad [u *_2 v] + \rho(x \otimes v) -(\sigma_{12}\otimes_{H} \mathrm{id})\rho(y \otimes u)
 + H(x \otimes y)\Bigr),
 \label{eq:proto-bracket}
\end{align}
for all $(x, u), (y, v) \in P_1 \oplus P_2$. The symmetry properties of
$h, \theta, H, \Theta$ follow from the commutativity of $*$ and
skew-symmetry of $[\cdot * \cdot]$. These twelve operations satisfy associativity, Jacobi, and Leibniz conditions that make
$(P, *, [\cdot * \cdot])$ a Poisson $H$-pseudoalgebra, see Eq. \eqref{def:Poisson-pseudo}.

\subsection*{Examples of proto-twilled Poisson $H$-pseudoalgebras}

We now present the main examples of proto-twilled Poisson
$H$-pseudoalgebras that will be used throughout the rest of the paper.

\begin{example}[Direct product]\label{ex:direct-product}
Let $(P_1, *_1, [\cdot *_1 \cdot])$ and $(P_2, *_2, [\cdot *_2 \cdot])$ be
two Poisson $H$-pseudoalgebras. Their \emph{direct product}
$(P_1 \oplus P_2, *_\mathrm{dir}, [\cdot *_\mathrm{dir} \cdot])$
is defined by
\begin{align*}
 (x, u) \ast_{\mathrm{dir}} (y, v)
 &:= (x *_1 y,\; u *_2 v), \\
 [(x, u) \ast_{\mathrm{dir}} (y, v)]
 &:= ([x *_1 y],\; [u *_2 v]),
\end{align*}
for $(x,u),(y,v) \in P_1 \oplus P_2$. This is a proto-twilled Poisson
$H$-pseudoalgebra in which both $P_1$ and $P_2$ are Poisson
$H$-pseudo-subalgebras. All mixed operations vanish, i.e.,
$\mu = \nu = \rho = \psi = h = \theta = H = \Theta = 0$. Hence, it is in fact a twilled Poisson
$H$-pseudoalgebra.
\end{example}

\begin{example}[Semidirect product]\label{ex:semidirect}
Let $(P, *, [\cdot * \cdot])$ be
a Poisson $H$-pseudoalgebra and
$(M, \mu, \rho)$ a representation of it. Their \emph{semidirect product}
$(P \oplus M, \ast_\ltimes, [\cdot\ast\cdot]_\ltimes)$ is defined by
\begin{align*}
 (x, u) \ast_\ltimes (y, v)
 &:= \bigl(x * y,\; \mu(x \otimes v) +(\sigma_{12}\otimes_{H} \mathrm{id}) \mu(y \otimes u)\bigr), \\
 [(x, u) \ast_\ltimes (y, v)]
 &:= \bigl([x* y],\; \rho(x \otimes v) -(\sigma_{12}\otimes_{H} \mathrm{id}) \rho(y \otimes u)\bigr),
\end{align*}
for $(x,u),(y,v) \in P \oplus M$. Then $(P \oplus M, *_\ltimes, [\cdot *_\ltimes \cdot])$ is a Poisson $H$-pseudoalgebra. From Eqs. \eqref{eq:proto-product}--\eqref{eq:proto-bracket}, we have
\[
*_1 = *, \quad *_2 = 0, \quad [\cdot *_1 \cdot] = [\cdot * \cdot], \quad [\cdot *_2 \cdot] = 0,
\]
\[
\nu = \psi = 0, \quad h = \theta = H = \Theta = 0.
\]
Here, $P \cong P \oplus \{0\}$ is a Poisson $H$-pseudo-subalgebra, while $M \cong \{0\} \oplus M$ is an abelian ideal with trivial pseudo-operations. Thus, this is a \emph{quasi-twilled} Poisson $H$-pseudoalgebra.
\end{example}

 Before proceeding, we recall the axioms required for a Poisson $H$-pseudoalgebra
$(P_1, \ast_1, [\cdot\ast_1\cdot])$ to act on another Poisson $H$-pseudoalgebra
$(P_2, \ast_2, [\cdot\ast_2\cdot])$. An action is given by $H^{\otimes 2}$-linear maps
$\mu, \rho: P_1 \otimes P_2 \to H^{\otimes 2} \otimes_H P_2$ such that $(P_2, \mu, \rho)$
forms a representation of $P_1$, and the following conditions hold
for all $x \in P_1$ and $u,v \in P_2$:
\begin{align}
 \mu(x \otimes (u \ast_2 v))
 &= (\mathrm{id}_{H^{\otimes 2}} \otimes \ast_2)\bigl(\mu(x \otimes u) \otimes v\bigr),
 \label{eq:action1}\\
 \mu(x \otimes [u \ast_2 v])
 &= [\mu(x \otimes u) \ast_2 v]
 - (\mathrm{id}_{H^{\otimes 2}} \otimes \ast_2)\bigl((\sigma_{12} \otimes_H \mathrm{id})(u \otimes \rho(x \otimes v))\bigr),
 \label{eq:action2}\\
 \rho(x \otimes (u \ast_2 v))
 &= \rho(x \otimes u) \ast_2 v
 + (\mathrm{id}_{H^{\otimes 2}} \otimes \ast_2)\bigl((\sigma_{12} \otimes_H \mathrm{id})(u \otimes \rho(x \otimes v))\bigr),
 \label{eq:action3}\\
 \rho(x \otimes [u \ast_2 v])
 &= [\rho(x \otimes u) \ast_2 v]
 + (\sigma_{12} \otimes_H \mathrm{id})[u \ast_2 \rho(x \otimes v)].
 \label{eq:action4}
\end{align}
These equations guarantee that the mixed terms in $P_1 \oplus P_2$ satisfy the pseudo-associativity, pseudo-Jacobi, and pseudo-Leibniz rules, as verified in the subsequent examples.
\begin{example}[Semidirect product from a representation]\label{ex:action-semidirect}
Let $(P_1, *_1, [\cdot *_1 \cdot])$ and $(P_2, *_2, [\cdot *_2 \cdot])$ be Poisson $H$-pseudoalgebras,
and suppose $P_1$ acts on $P_2$ via a representation $(\mu, \rho)$. The direct sum $P_1 \oplus P_2$
inherits a Poisson $H$-pseudoalgebra structure, called the \emph{action semidirect product}, with operations
\begin{align*}
 (x,u) *_\ltimes (y,v)
 &:= \bigl( x *_1 y,\; u *_2 v + \mu(x \otimes v) + (\sigma_{12}\otimes_{H} \mathrm{id})\mu(y \otimes u) \bigr), \\
 [(x,u) *_\ltimes (y,v)]
 &:= \bigl( [x *_1 y],\; [u *_2 v] + \rho(x \otimes v) - (\sigma_{12}\otimes_{H} \mathrm{id})\rho(y \otimes u) \bigr),
\end{align*}
for all $(x,u), (y,v) \in P_1 \oplus P_2$. Here $P_1 \cong P_1 \oplus \{0\}$ is a Poisson $H$-pseudo-subalgebra,
while $P_2 \cong \{0\} \oplus P_2$ is generally an ideal. Thus, $(P_1 \oplus P_2, *_\ltimes, [\cdot *_\ltimes \cdot])$ is a \emph{quasi-twilled} Poisson $H$-pseudoalgebra. (When $*_2 = 0$ and $[\cdot *_2 \cdot] = 0$, this reduces to the standard semidirect product of a Poisson pseudoalgebra by a module.)
\end{example}

\begin{example}[Twisted semidirect product]\label{ex:twisted-semidirect}
Let $(P, *, [\cdot * \cdot])$ be a Poisson $H$-pseudoalgebra, $(M, \mu, \rho)$ a representation of $P$,
and $(h_0, H_0) \in Z^2_{\mathrm{FGV}}(P, M)$ a Poisson pseudo $2$-cocycle. The direct sum $P \oplus M$
carries a Poisson $H$-pseudoalgebra structure, called the \emph{twisted semidirect product}, defined by
\begin{align*}
 (x,u) \ast_{h_0} (y,v)
 &:= \bigl(x * y,\; \mu(x\otimes v) + (\sigma_{12}\otimes_{H} \mathrm{id})\mu(y\otimes u) + h_0(x,y)\bigr), \\
 [(x,u) \ast_{H_0} (y,v)]
 &:= \bigl([x * y],\; \rho(x\otimes v) - (\sigma_{12}\otimes_{H} \mathrm{id})\rho(y\otimes u) + H_0(x,y)\bigr),
\end{align*}
 for $(x,u),(y,v) \in P\oplus M$.
\end{example}

\begin{example}[Reynolds-type quasi-twilled structure]\label{ex:reynolds-semidirect}
Let $(P, [\cdot * \cdot])$ be a Lie $H$-pseudoalgebra (i.e., a Poisson $H$-pseudoalgebra with trivial associative pseudo-product $x * y = 0$ for all $x,y \in P$). Consider the adjoint representation $\rho^{\mathrm{ad}}(x \otimes u) := [x * u]$ of $P$ on itself, and take the Lie pseudo $2$-cocycle $H_0 = -[\cdot * \cdot]$, i.e.,
\[
H_0(x,y) := -[x * y] \in H^{\otimes 2} \otimes_H P.
\]
Define a Lie pseudobracket on $P \oplus P$ by
\[
[(x,u) *_- (y,v)]
:= \bigl( [x * y],\; [x * v] - (\sigma_{12} \otimes_H \mathrm{id})[y * u] - [x * y] \bigr),
\]
for all $(x,u),(y,v) \in P \oplus P$. This defines a quasi-twilled Lie $H$-pseudoalgebra
$(P \oplus P, P, P)$, where $\{0\} \oplus P$ is an abelian ideal and $P \oplus \{0\}$ is not a subalgebra.

A linear map $T: P \to P$ is called a \emph{Reynolds operator} on $P$ if its graph
$\mathrm{Gr}(T) = \{(T(u), u) \mid u \in P\}$ is a Lie sub-pseudoalgebra of
$(P \oplus P, *_-)$. This condition is equivalent to the identity
\[
[T(u) * T(v)]
= (\mathrm{id}_{H^{\otimes 2}} \otimes_H T)\Bigl([T(u) * v]
- (\sigma_{12} \otimes_H \mathrm{id})[T(v) * u] - [T(u) * T(v)]\Bigr),
\]
for all $u,v \in P$.
\end{example}

\begin{proposition}\label{prop:modified-semidirect}
Let $(P, \ast, [\cdot\ast\cdot])$ be a Poisson $H$-pseudoalgebra.
Then $(P\oplus P,\, \ast_{\mathrm{mod}},\, [\cdot\ast\cdot]_{\mathrm{mod}})$
is a proto-twilled Poisson $H$-pseudoalgebra, where for all
$(x,u),(y,v)\in P\oplus P$,
\begin{align}
 (x,u)\ast_{\mathrm{mod}}(y,v)
 &:= \bigl(x\ast y + u\ast v,\;\; x\ast v + u\ast y\bigr),
 \label{eq:mod-product}\\
 [(x,u)\ast_{\mathrm{mod}}(y,v)]
 &:= \bigl([x\ast y]+[u\ast v],\;\; [x\ast v]+[u\ast y]\bigr),
 \label{eq:mod-bracket}
\end{align}
with values understood in $H^{\otimes 2}\otimes_H(P\oplus P)$ via the
canonical identification. This is called the \emph{modified semidirect
product} of $P$ with itself.
\end{proposition}

\subsection{Deformation maps}
\noindent Let $r:P_2 \to P_1$ be a homomorphism of the left $H$ module. Define the graph of $r$ as $
 \mathrm{Gr}(r): = \{(r(x),x) \mid x \in P_2\}.$
\begin{definition}\label{def:deformation-map}
Let $(P = P_1\oplus P_2, \ast, [\cdot\ast\cdot])$ be a proto-twilled
Poisson $H$-pseudoalgebra. An $H$-linear map $r: P_2 \to P_1$ is called
a \emph{deformation map} if its graph
$
 \mathrm{Gr}(r) $
is a Poisson $H$-pseudo-subalgebra of $(P, \ast, [\cdot\ast\cdot])$.
\end{definition}

Equivalently, an $H$-linear map $r: P_2 \to P_1$ is a deformation map if and only if the following two identities  hold for all $u, v \in P_2$:
\begin{align}
 &r(u)\ast_1 r(v) + \nu(u\otimes r(v)) +(\sigma_{12}\otimes_{H} \mathrm{id})\nu(v\otimes r(u))
 + \theta(u\otimes v)\nonumber\\
 &= (\mathrm{id}_{H^{\otimes 2}}\otimes_H r)\bigl(u\ast_2 v + \mu(r(u)\otimes v)
 +(\sigma_{12}\otimes_{H} \mathrm{id})\mu(r(v)\otimes u) + h(r(u)\otimes r(v))\bigr),
 \label{eq:defmap1}\\
 &[r(u)\ast_1 r(v)] + \psi(u\otimes r(v)) - (\sigma_{12}\otimes_H\mathrm{id})\psi(v\otimes r(u))
 + \Theta(u\otimes v)\nonumber
 \\ &= (\mathrm{id}_{H^{\otimes 2}}\otimes_H r)\bigl([u\ast_2 v] + \rho(r(u)\otimes v)
 - (\sigma_{12}\otimes_H\mathrm{id})\rho(r(v)\otimes u) + H(r(u)\otimes r(v))\bigr).
 \label{eq:defmap2}
\end{align}

\begin{proposition}\label{prop:induced-Poisson}
Let $(P = P_1\oplus P_2, \ast, [\cdot\ast\cdot])$ be a proto-twilled
Poisson $H$-pseudoalgebra and $r: P_2\to P_1$ a deformation map.
Then the vector space $P_2$ inherits a Poisson $H$-pseudoalgebra
structure $(P_2)_r := (P_2, \ast_r, [\cdot\ast_r\cdot])$, where for all $u,v\in P_2$,
\begin{align}
 u \ast_r v
 &:= \mathrm{pr}_2\bigl((r(u),u)\ast(r(v),v)\bigr) \nonumber\\
 &= u\ast_2 v + \mu(r(u)\otimes v) + (\sigma_{12}\otimes_{H} \mathrm{id})\mu(r(v)\otimes u)
 + h(r(u)\otimes r(v)),
 \label{eq:induced-product}\\
 [u\ast_r v]
 &:= \mathrm{pr}_2\bigl[(r(u),u)\ast(r(v),v)\bigr] \nonumber\\
 &= [u\ast_2 v] + \rho(r(u)\otimes v)
 - (\sigma_{12}\otimes_{H} \mathrm{id}) \rho(r(v)\otimes u)
 + H(r(u)\otimes r(v)).
 \label{eq:induced-bracket}
\end{align}
Here $\mathrm{pr}_2: P_1\oplus P_2 \to P_2$ denotes the canonical projection,
extended to $H^{\otimes 2}\otimes_H(P_1\oplus P_2)$ by
$\mathrm{id}_{H^{\otimes 2}}\otimes\mathrm{pr}_2$.
\end{proposition}

\begin{proof}
By Definition~\ref{def:deformation-map}, the graph $\mathrm{Gr}(r) = \{(r(u), u) \mid u \in P_2\}$
is a Poisson $H$-pseudo-subalgebra of $(P, \ast, [\cdot\ast\cdot])$.
Consider the map
$
 \phi: P_2 \to \mathrm{Gr}(r), \quad u \mapsto (r(u), u).
$
Since $\phi$ is the inverse of the restriction $\mathrm{pr}_2|_{\mathrm{Gr}(r)}$, it is an isomorphism
of left $H$-modules. The operations $\ast_r$ and $[\cdot\ast_r\cdot]$ on $P_2$ are defined precisely as the transport of the pseudo-product and pseudo-bracket from $\mathrm{Gr}(r)$ via $\phi$, i.e.,\begin{align*}
(\mathrm{id}_{H^{\otimes 2}}\otimes\phi)(u \ast_r v) &= (r(u), u) \ast (r(v), v) \\(\mathrm{id}_{H^{\otimes 2}}\otimes\phi)([u\ast_r v]) &= [(r(u), u) \ast (r(v), v)].
\end{align*}
Expanding the right-hand sides using Eqs. \eqref{eq:proto-product} and \eqref{eq:proto-bracket}
and applying $\mathrm{pr}_2$ yields exactly the Eqs. \eqref{eq:induced-product} and \eqref{eq:induced-bracket}.
Because $\mathrm{Gr}(r)$ satisfies all Poisson $H$-pseudoalgebra axioms
and $\phi$ is an $H$-linear isomorphism that intertwines the operations, $(P_2, \ast_r, [\cdot\ast_r\cdot])$
inherits these axioms.
Hence, $(P_2)_r$ is a Poisson $H$-pseudoalgebra.
\end{proof}
\subsection*{Classical operators as deformation maps}
We now show that various classical operators on Poisson $H$-pseudoalgebras
arise as deformation maps in suitable proto-twilled structures, thus being
unified within a single framework.

\begin{example}Consider the direct product proto-twilled Poisson $H$-pseudoalgebra
$(P^{\mathrm{new}} = P_2 \oplus P_1, \ast_{\mathrm{dir}}, [\cdot\ast\cdot]_{\mathrm{dir}})$
from Example~\ref{ex:direct-product}, where the pseudo-operations are defined
componentwise. Here, we identify $P_2$ as the first summand and
$P_1$ as the second. An $H$-linear map $\varphi: P_1\to P_2$ is a Poisson
homomorphism if and only if its graph
$\mathrm{Gr}(\varphi) = \{(\varphi(x),x)\mid x\in P_1\}$ is a Poisson
$H$-pseudo-subalgebra of $(P^{\mathrm{new}}, \ast_{\mathrm{dir}}, [\cdot\ast\cdot]_{\mathrm{dir}})$.
Indeed, for any $x,y\in P_1$,
\[
 (\varphi(x),x) \ast_{\mathrm{dir}} (\varphi(y),y)
 = \bigl(\varphi(x)\ast_2\varphi(y),\; x\ast_1 y\bigr),
\]
which belongs to $\mathrm{Gr}(\varphi)$ precisely when
$\varphi(x)\ast_2\varphi(y) = (\mathrm{id}_{H^{\otimes 2}}\otimes_H \varphi)(x\ast_1 y)$.
An identical computation holds for the Lie pseudo-bracket.
Therefore, by Definition~\ref{def:deformation-map} and considering $P_1^{\mathrm{new}}=P_2$ and
$P_2^{\mathrm{new}}=P_1$, every Poisson homomorphism is a deformation map in the proto-twilled Poisson $H$-pseudoalgebra $(P_2\oplus P_1, \ast_{\mathrm{dir}},
[\cdot\ast\cdot]_{\mathrm{dir}})$.
\end{example}

\begin{example}[Poisson derivations]\label{ex:der}
Let $(P, \ast, [\cdot\ast\cdot])$ be a Poisson $H$-pseudoalgebra and
$(M, \mu, \rho)$ a representation of it. An $H$-linear map $D: P\to M$
is a \emph{Poisson $H$-derivation} with values in $M$ if
\begin{align*}
 (\mathrm{id}_{H^{\otimes 2}}\otimes D)(x\ast y)
 &= \mu(x\otimes D(y)) + (\sigma_{12}\otimes_{H} \mathrm{id})\mu(y\otimes D(x)),\\
 (\mathrm{id}_{H^{\otimes 2}}\otimes D)[x\ast y]
 &= \rho(x\otimes D(y)) - (\sigma_{12}\otimes_H\mathrm{id})\,\rho(y\otimes D(x)),
\end{align*}
for all $x,y\in P$. A Poisson derivation is precisely a Poisson
pseudo $1$-cocycle of $(P, \ast, [\cdot\ast\cdot])$ with coefficients in
$(M, \mu, \rho)$. One verifies directly that $D: P\to M$ is a Poisson derivation if and only if
its graph $\mathrm{Gr}(D) = \{(D(x),x)\mid x\in P\} \subset M\oplus P$ is a Poisson $H$-pseudo-subalgebra of the right semidirect product
$(M\oplus P, \ast_\rtimes, [\cdot\ast\cdot]_\rtimes)$ of
Example~\ref{ex:semidirect}. Hence a Poisson derivation is a
deformation map in the proto-twilled Poisson $H$-pseudoalgebra
$(M\oplus P, \ast_\rtimes, [\cdot\ast\cdot]_\rtimes)$.
\end{example}
 \begin{example}\label{ex:partial-der}
Let $H=\mathbf{k}[\partial]$ and let $(R,[\cdot\ast\cdot])$ be any Lie conformal
algebra with trivial pseudo-product, viewed as a Poisson $H$-pseudoalgebra with
adjoint representation. The map $D=\partial:R\to R$ is $H$-linear, and sesquilinearity gives
$[\partial a_\lambda b]=-\lambda[a_\lambda b]$, $[a_\lambda\partial b]=(\partial+\lambda)[a_\lambda b]$, hence
$
 [\partial a_\lambda b]+[a_\lambda\partial b]=\partial[a_\lambda b].
$
So $\partial$ is a derivation, and by Example~\ref{ex:der} a deformation
map in $(R\oplus R,\ast_\rtimes,[\cdot\ast\cdot]_\rtimes)$. For the Witt Lie conformal algebra, the
equation $u(s+t)=u(s)+u(t)$ shows that the derivations $L\mapsto u(\partial)L$ are exactly the multiples of $\partial$.
\end{example}
\begin{example}[Relative Rota--Baxter operators of weight 0]\label{ex:RBO-weight0}
Let $(P, \ast, [\cdot\ast\cdot])$ be a Poisson $H$-pseudoalgebra and
$(M, \mu, \rho)$ a representation. An $H$-linear map $r: M\to P$ is
a \emph{relative Rota--Baxter operator of weight $0$} (also called an
\emph{$\mathcal{O}$-operator}) if
\begin{align*}
 r(u)\ast r(v)
 &= (\mathrm{id}_{H^{\otimes 2}}\otimes r)\bigl(\mu(r(u)\otimes v)
 +(\sigma_{12}\otimes_{H} \mathrm{id}) \mu(r(v)\otimes u)\bigr),\\
 [r(u)\ast r(v)]
 &= (\mathrm{id}_{H^{\otimes 2}}\otimes r)\bigl(\rho(r(u)\otimes v)
 - (\sigma_{12}\otimes_H\mathrm{id})\,\rho(r(v)\otimes u)\bigr),
\end{align*}
for all $u,v\in M$. One verifies directly that $r: M\to P$ is a relative
Rota--Baxter operator of weight $0$ if and only if
$\mathrm{Gr}(r) = \{(r(u),u)\mid u\in M\}$ is a Poisson
$H$-pseudo-subalgebra of the semidirect product
$(P\oplus M, \ast_\ltimes, [\cdot\ast\cdot]_\ltimes)$ defined in
Example~\ref{ex:semidirect}. Hence, a relative Rota--Baxter operator
of weight $0$ is precisely a deformation map in the proto-twilled
Poisson $H$-pseudoalgebra $(P\oplus M, \ast_\ltimes, [\cdot\ast\cdot]_\ltimes)$.

When $(M, \mu, \rho) = (P, \mu^{\mathrm{ad}}, \rho^{\mathrm{ad}})$ is
the adjoint representation, a relative Rota--Baxter operator of weight
$0$ is simply called a \emph{Rota--Baxter operator of weight $0$} on
the Poisson $H$-pseudoalgebra $P$.
\end{example}
\begin{example}[Relative Rota--Baxter operators of weight $1$]\label{ex:RBO-weight1}
Let $(P_1, \ast_1, [\cdot\ast_1\cdot])$ be a Poisson $H$-pseudoalgebra acting
on another Poisson $H$-pseudoalgebra $(P_2, \ast_2, [\cdot\ast_2\cdot])$
via $H^{\otimes 2}$-linear maps $\mu, \rho: P_1 \otimes P_2 \to H^{\otimes 2} \otimes_H P_2$ satisfying the Eqs. \eqref{eq:action1}--\eqref{eq:action4}.
An $H$-linear map $r: P_2 \to P_1$ is a \emph{relative Rota--Baxter operator of weight $1$}
if it satisfies
\begin{align*}
 r(u) \ast_1 r(v)
 &= (\mathrm{id}_{H^{\otimes 2}} \otimes_H r)\bigl(u \ast_2 v + \mu(r(u) \otimes v)
 + (\sigma_{12}\otimes_{H} \mathrm{id})\mu(r(v) \otimes u)\bigr),\\
 [r(u) \ast_1 r(v)]
 &= (\mathrm{id}_{H^{\otimes 2}} \otimes_H r)\bigl([u \ast_2 v] + \rho(r(u) \otimes v)
 - (\sigma_{12} \otimes_H \mathrm{id})\,\rho(r(v) \otimes u)\bigr),
\end{align*}
for all $u,v \in P_2$. When the Poisson $H$-pseudoalgebra structure on
$P_2$ is trivial, i.e., $\ast_2 = 0$ and $[\cdot\ast_2\cdot] = 0$), this
reduces to a relative Rota--Baxter operator of weight $0$ on $P_1$ with respect
to the representation $(P_2, \mu, \rho)$.
Moreover, $r$ is precisely a deformation map in the action semidirect product proto-twilled Poisson $H$-pseudoalgebra $(P_1 \oplus P_2, \ast_\ltimes, [\cdot\ast\cdot]_\ltimes)$ defined in Example~\ref{ex:action-semidirect}.
\end{example}
\begin{proposition}\label{prop:RBO1-graph}
Consider the Example~\ref{ex:RBO-weight1}, an $H$-linear map
$r: P_2\to P_1$ is a relative Rota--Baxter operator of weight $1$ if
and only if
$\mathrm{Gr}(r) = \{(r(u),u)\mid u\in P_2\}$ is a Poisson
$H$-pseudo-subalgebra of the quasi-twilled Poisson $H$-pseudoalgebra
$(P_1\oplus P_2, \ast_\ltimes, [\cdot\ast\cdot]_\ltimes)$ of
Example~\ref{ex:action-semidirect}.
\end{proposition}

\begin{proof}
By direct computation, the graph condition for
$\mathrm{Gr}(r)\subseteq P_1\oplus P_2$ to be closed under
$\ast_\ltimes$ reads:
\[
 (r(u),u)\ast_\ltimes(r(v),v)
 = \bigl(r(u)\ast_1 r(v),\; u\ast_2 v
 + \mu(r(u)\otimes v) + (\sigma_{12}\otimes_Hid) \mu(r(v)\otimes u)\bigr)
 \in \mathrm{Gr}(r),
\]
which holds if and only if
\[
 r(u)\ast_1 r(v)
 = (\mathrm{id}_{H^{\otimes 2}}\otimes_H r)\bigl(u\ast_2 v
 + \mu(r(u)\otimes v) + (\sigma_{12}\otimes_Hid)\mu(r(v)\otimes u)\bigr).
\]
For the pseudo-bracket, closure of $\mathrm{Gr}(r)$ under
$[\cdot\ast\cdot]_\ltimes$ requires:
\begin{align*}
 &[(r(u),u)\ast (r(v),v)]_\ltimes
 \\&\quad= \bigl([r(u)\ast_1 r(v)],\;
 [u\ast_2 v] + \rho(r(u)\otimes v)
 - (\sigma_{12}\otimes_H\mathrm{id})\rho(r(v)\otimes u)\bigr)
 \in \mathrm{Gr}(r),
\end{align*}
which holds if and only if
\[
 [r(u)\ast_1 r(v)]
 = (\mathrm{id}_{H^{\otimes 2}}\otimes_H r)\bigl([u\ast_2 v]
 + \rho(r(u)\otimes v) - (\sigma_{12}\otimes_H\mathrm{id})\rho(r(v)\otimes u)\bigr).
\]
Together, these two identities are precisely the defining equations of a
relative Rota--Baxter operator of weight $1$ given in
Example~\ref{ex:RBO-weight1}. Hence $\mathrm{Gr}(r)$ is a Poisson
$H$-pseudo-subalgebra if and only if $r$ is such an operator.
\end{proof}

\noindent It follows from Proposition~\ref{prop:RBO1-graph} that a
relative Rota--Baxter operator of weight $1$ is a deformation map in
the proto-twilled Poisson $H$-pseudoalgebra
$(P_1\oplus P_2, \ast_\ltimes, [\cdot\ast\cdot]_\ltimes)$.

\begin{example}[Crossed homomorphisms]\label{ex:crossed-hom}
In the setting of Example~\ref{ex:action-semidirect}, let $(P_1, \ast_1, [\cdot\ast_1\cdot])$ and
$(P_2, \ast_2, [\cdot\ast_2\cdot])$ be Poisson $H$-pseudoalgebras, with $P_1$ acting on $P_2$ via
$(\mu, \rho)$. An $H$-linear map $D: P_1\to P_2$ is a \emph{relative crossed homomorphism} if it satisfies
\begin{align}\label{crossed1}
 (\mathrm{id}_{H^{\otimes 2}}\otimes_H D)(x \ast_1 y)
 &= \mu(x\otimes D(y)) + (\sigma_{12}\otimes_H\mathrm{id})\mu(y\otimes D(x))
 + D(x)\ast_2 D(y),\\ \label{crossed2}
 (\mathrm{id}_{H^{\otimes 2}}\otimes_H D)[x\ast_1 y]
 &= \rho(x\otimes D(y)) - (\sigma_{12}\otimes_H\mathrm{id})\rho(y\otimes D(x))
 + [D(x)\ast_2 D(y)],
\end{align}
for all $x,y\in P_1$. When the Poisson $H$-pseudoalgebra structure on $P_2$ is trivial
(i.e., $\ast_2=0$ and $[\cdot\ast_2\cdot]=0$), this reduces to a Poisson derivation
from $P_1$ to the representation $(P_2, \mu, \rho)$.

One verifies directly that $D: P_1\to P_2$ is a relative crossed homomorphism if and only if
$\mathrm{Gr}(D) = \{(D(x),x)\mid x\in P_1\} \subset P_2\oplus P_1$ is a Poisson
$H$-pseudo-subalgebra of the right action semidirect product
$(P_2\oplus P_1, \ast_\rtimes, [\cdot\ast\cdot]_\rtimes)$. Hence a relative crossed
homomorphism is precisely a deformation map in this proto-twilled Poisson $H$-pseudoalgebra.
\end{example}

\begin{example}[Twisted Rota--Baxter operators]\label{ex:twisted-RBO}
Let $(P, \ast, [\cdot\ast\cdot])$ be a Poisson $H$-pseudoalgebra,
$(M, \mu, \rho)$ a representation, and
$(h_0, H_0)\in Z^2_{\mathrm{FGV}}(P,M)$ a Poisson pseudo $2$-cocycle.
An $H$-linear map $r: M\to P$ is an \emph{$(h_0,H_0)$-twisted Rota--Baxter operator} if
\begin{align*}
 r(u) \ast r(v)
 &= (\mathrm{id}_{H^{\otimes 2}} \otimes_H r)\bigl(\mu(r(u)\otimes v) +(\sigma_{12}\otimes_H\mathrm{id})\mu(r(v)\otimes u)
 + h_0(r(u),r(v))\bigr),\\
 [r(u) \ast r(v)]
 &= (\mathrm{id}_{H^{\otimes 2}} \otimes_H r)\bigl(\rho(r(u)\otimes v) - (\sigma_{12}\otimes_H\mathrm{id})\,\rho(r(v)\otimes u)
 + H_0(r(u),r(v))\bigr),
\end{align*}
for all $u,v\in M$. One verifies directly that $r: M\to P$ is an
$(h_0,H_0)$-twisted Rota--Baxter operator if and only if
$\mathrm{Gr}(r) = \{(r(u),u)\mid u\in M\}$ is a Poisson
$H$-pseudo-subalgebra of the twisted semidirect product
$(P\oplus M, \ast_{h_0}, [\cdot\ast\cdot]_{H_0})$ from
Example~\ref{ex:twisted-semidirect}. Hence every twisted Rota--Baxter
operator is a deformation map in a suitable proto-twilled Poisson
$H$-pseudoalgebra.
\end{example}

\begin{example}[Reynolds operators]\label{ex:reynolds}
Let $(P, \ast, [\cdot\ast\cdot])$ be a Poisson $H$-pseudoalgebra. An
$H$-linear map $r: P\to P$ is a \emph{Reynolds operator} on $P$ if
\begin{align*}
 r(u) \ast r(v)
 &= (\mathrm{id}_{H^{\otimes 2}} \otimes_H r)\bigl(r(u)\ast v
 + u \ast r(v) - r(u)\ast r(v)\bigr),\\
 [r(u)\ast r(v)]
 &= (\mathrm{id}_{H^{\otimes 2}} \otimes_H r)\bigl([r(u)\ast v]
 + [u \ast r(v)] - [r(u)\ast r(v)]\bigr),
\end{align*}
for all $u,v\in P$. Reynolds operators are special cases of twisted
Rota--Baxter operators corresponding to the Poisson pseudo $2$-cocycle
$(h_0,H_0) = (-\ast, -[\cdot\ast\cdot])$ on the adjoint representation.
One verifies that $r: P\to P$ is a Reynolds operator if and only if
$\mathrm{Gr}(r) = \{(r(u),u) \mid u\in P\}$ is a Poisson
$H$-pseudo-subalgebra of the Reynolds semidirect product
$(P\oplus P, \ast_-, [\cdot\ast\cdot]_-)$ of
Example~\ref{ex:reynolds-semidirect}. Hence Reynolds operators are
deformation maps in the proto-twilled Poisson $H$-pseudoalgebra
$(P\oplus P, \ast_-, [\cdot\ast\cdot]_-)$.
\end{example}

\begin{example}\label{ex:reynolds-k2}
Let $H$ be a cocommutative Hopf algebra and $P=He_1\oplus He_2$ free of rank two, with
\[
 (xe_1)\ast(ye_1)=(x\otimes y)\otimes_H e_1,\quad
 (xe_2)\ast(ye_2)=(x\otimes y)\otimes_H e_2,\quad
 (xe_i)\ast(ye_j)=0\ \ (i\neq j),
\]
and $[\cdot\ast\cdot]=0$. This is a Poisson $H$-pseudoalgebra with commutative
associative pseudo-product (the current pseudoalgebra of $\mathbf{k}^2$ with
componentwise product). Let $r:P\to P$ be the $H$-linear map
$r(xe_1)=xe_1$, $r(xe_2)=0$.

We check that $r$ is a Reynolds operator. For $u=xe_i$ and $w=ye_j$,
\[
 r(u)\ast r(w)=\delta_{i1}\delta_{j1}\,(x\otimes y)\otimes_H e_1,
\]
and
\[
 r(u)\ast w+u\ast r(w)-r(u)\ast r(w)
 =\delta_{ij}\bigl(\delta_{i1}+\delta_{j1}-\delta_{i1}\delta_{j1}\bigr)(x\otimes y)\otimes_H e_i .
\]
If $i\neq j$, both sides are $0$. If $i=j=1$, the right-hand side is
$(x\otimes y)\otimes_H e_1$. If $i=j=2$, it is $0$. Applying
$\mathrm{id}_{H^{\otimes2}}\otimes_H r$, which fixes $e_1$ and kills $e_2$, gives
\[
 (\mathrm{id}_{H^{\otimes2}}\otimes_H r)\bigl(r(u)\ast w+u\ast r(w)-r(u)\ast r(w)\bigr)
 =\delta_{i1}\delta_{j1}\,(x\otimes y)\otimes_H e_1=r(u)\ast r(w).
\]
The bracket identity holds trivially since $[\cdot\ast\cdot]=0$. Hence $r$ is a
Reynolds operator on $P$.
\end{example}
\begin{proposition}\label{prop:reynolds-derivation}
Let $(P, \ast, [\cdot\ast\cdot])$ be a Poisson $H$-pseudoalgebra. An invertible
$H$-linear map $r: P\to P$ is a Reynolds operator on $P$ if and only if
the map $D := r^{-1} - \mathrm{id}_P: P\to P$ is a Poisson derivation
on $P$ with values in the adjoint representation.
\end{proposition}

\begin{proof}
The Reynolds conditions for $r$ are, for all $x,y\in P$:
\begin{align*}
 r(x) \ast r(y)
 &= (\mathrm{id}_{H^{\otimes 2}}\otimes_H r)\bigl(r(x)\ast y
 + x\ast r(y) - r(x)\ast r(y)\bigr),\\
 [r(x)\ast r(y)]
 &= (\mathrm{id}_{H^{\otimes 2}}\otimes_H r)\bigl([r(x)\ast y]
 + [x\ast r(y)] - [r(x)\ast r(y)]\bigr).
\end{align*}
Since $r$ is invertible and $H$-linear, its inverse $r^{-1}$ is also
$H$-linear, and we may apply $\mathrm{id}_{H^{\otimes 2}}\otimes_H r^{-1}$
to both sides of each identity. For the associative part, this yields
\[
 (\mathrm{id}_{H^{\otimes 2}}\otimes_H r^{-1})(r(x)\ast r(y))
 = r(x)\ast y + x\ast r(y) - r(x)\ast r(y).
\]
Assuming $u = r(x)$ and $v = r(y)$ (so $x = r^{-1}(u)$ and $y = r^{-1}(v)$),
we obtain
\[
 (\mathrm{id}_{H^{\otimes 2}}\otimes_H r^{-1})(u\ast v)
 = u\ast r^{-1}(v) + r^{-1}(u)\ast v - u\ast v.
\]
Subtracting $u\ast v$ from both sides gives
\[
 (\mathrm{id}_{H^{\otimes 2}}\otimes_H r^{-1})(u\ast v) - u\ast v
 = u\ast(r^{-1}(v)-v) + (r^{-1}(u)-u)\ast v.
\]
Using $r^{-1}-\mathrm{id}_P = D$, we see that
\[
 (\mathrm{id}_{H^{\otimes 2}}\otimes_H D)(u\ast v)
 = D(u)\ast v + u\ast D(v),
\]
which is precisely the associative derivation condition for $D$
with respect to the adjoint action $\mu^{\mathrm{ad}}(x\otimes y) = x\ast y$.
An identical computation applied to the Lie pseudo-bracket yields
\[
 (\mathrm{id}_{H^{\otimes 2}}\otimes_H D)[u\ast v]
 = [D(u)\ast v] + [u\ast D(v)].
\]
this corresponds to the Lie derivation condition for $\rho^{\mathrm{ad}}(x\otimes y) = [x\ast y]$.
Therefore, $D = r^{-1} - \mathrm{id}_P$ is a Poisson derivation.
The converse is easy to follow.
\end{proof}
\begin{example}[Modified Rota--Baxter operators]\label{ex:modified-RBO}
Let $(P, \ast, [\cdot\ast\cdot])$ be a Poisson $H$-pseudoalgebra. An
$H$-linear map $r: P\to P$ is a \emph{modified Rota--Baxter operator}
on $P$ if
\begin{align*}
 r(u)\ast r(v)
 &= (\mathrm{id}_{H^{\otimes 2}}\otimes_H r)\bigl(r(u)\ast v + u\ast r(v)\bigr)
 - u\ast v,\\
 [r(u)\ast r(v)]
 &= (\mathrm{id}_{H^{\otimes 2}}\otimes_H r)\bigl([r(u)\ast v] + [u\ast r(v)]\bigr)
 - [u\ast v],
\end{align*}
for all $u,v\in P$. One verifies directly that $r: P\to P$ is a modified
Rota--Baxter operator if and only if its graph $\mathrm{Gr}(r) = \{(r(u), u) \mid u\in P\}$
is a Poisson $H$-pseudo-subalgebra of the modified semidirect product
$(P\oplus P, \ast_{\mathrm{mod}}, [\cdot\ast\cdot]_{\mathrm{mod}})$
defined in Proposition~\ref{prop:modified-semidirect}. Hence modified
Rota--Baxter operators are precisely deformation maps in the proto-twilled
Poisson $H$-pseudoalgebra $(P\oplus P, \ast_{\mathrm{mod}}, [\cdot\ast\cdot]_{\mathrm{mod}})$.
\end{example}
\begin{proposition}\label{prop:modified-RBO1-relation}
Let $(P, \ast, [\cdot\ast\cdot])$ be a Poisson $H$-pseudoalgebra. An
$H$-linear map $r: P\to P$ is a Rota--Baxter operator of weight $1$
if and only if $r' := \mathrm{id}_P + 2r$ is a modified Rota--Baxter
operator on $P$.
\end{proposition}
\begin{proof}
Set $r' = \mathrm{id}_P + 2r$. Since $r$ is $H$-linear, $r'$ extends uniquely to an
$H^{\otimes 2}$-linear map on $H^{\otimes 2} \otimes_H P$, which we denote by
$\mathrm{id}_{H^{\otimes 2}} \otimes_H r'$. For all $x,y\in P$, we compute the
modified Rota--Baxter condition for $r'$:
\begin{align*}
 & \quad r'(x) \ast r'(y) - (\mathrm{id}_{H^{\otimes 2}}\otimes_H r')\bigl(r'(x) \ast y + x \ast r'(y)\bigr) + x \ast y \\
 &\quad = (x+2r(x)) \ast (y+2r(y)) - (\mathrm{id}_{H^{\otimes 2}}\otimes_H (\mathrm{id}_P + 2r))\bigl((x+2r(x)) \ast y + x \ast (y+2r(y))\bigr) + x \ast y\\&\quad=(x \ast y + 2x \ast r(y) + 2r(x) \ast y + 4r(x) \ast r(y))\\
 &\qquad - (\mathrm{id}_{H^{\otimes 2}}\otimes_H (\mathrm{id}_P + 2r)) (2(x \ast y) + 2r(x) \ast y + 2x \ast r(y))+ x \ast y \\
 &\quad= 4\Bigl(r(x) \ast r(y) - (\mathrm{id}_{H^{\otimes 2}}\otimes_H r)\bigl(x \ast y + r(x) \ast y + x \ast r(y)\bigr)
\end{align*} This expression vanishes if and only if $r$ satisfies the Rota--Baxter identity of weight $1$:
\[
 r(x) \ast r(y) = (\mathrm{id}_{H^{\otimes 2}}\otimes_H r)\bigl(x \ast y + r(x) \ast y + x \ast r(y)\bigr).
\]
An identical computation using the Lie pseudo-bracket $[\cdot\ast\cdot]$ shows that the
modified bracket condition for $r'$ is equivalent to the weight-$1$ Rota--Baxter bracket
condition for $r$. Hence, $r$ is a Rota--Baxter operator of weight $1$ if and only if
$r'$ is a modified Rota--Baxter operator.
\end{proof}

\subsection*{Scalar deformations and the semi-classical limit}

We generalize the semi-classical limit construction to the framework of
proto-twilled Poisson $H$-pseudoalgebras, following the approach of
\cite{DMS2025} for classical Poisson algebras.

A \emph{proto-twilled commutative $H$-pseudoalgebra} is an associative
$H$-pseudoalgebra $(P, \ast)$ whose underlying left $H$-module decomposes
as a direct sum $P = P_1 \oplus P_2$ of $H$-submodules, with commutative multiplication $\ast$ satisfying $x \ast y = (\sigma_{12} \otimes_H \mathrm{id})(y \ast x)$
for all $x,y \in P$.\\
An $H$-linear map $r: P_2 \to P_1$ is called a
\emph{deformation map} if its graph $\mathrm{Gr}(r) = \{(r(u), u) \mid u \in P_2\}$
is closed under $\ast$, i.e., it forms a sub-pseudoalgebra of $(P, \ast)$.
\par Let $(P = P_1 \oplus P_2, \ast)$ be a proto-twilled commutative $H$-pseudoalgebra.
Consider the space $P[[t]]$ of formal power series in a formal parameter $t$ with
coefficients in $P$. This space inherits a natural $H$-module structure over
$\mathbf{k}[[t]]$ via $P[[t]] \cong P_1[[t]] \oplus P_2[[t]]$. \\
A \emph{formal
associative deformation} of $(P, \ast)$ is a family of pseudo-products
\[
 \ast_t = \ast_0 + t \ast_1 + t^2 \ast_2 + \cdots
 \in \mathrm{Hom}(P^{\otimes 2}, H^{\otimes 2} \otimes_H P)[[t]],
\]
with $\ast_0 = \ast$, such that $(P[[t]], \ast_t)$ is a proto-twilled associative
$H$-pseudoalgebra over $\mathbf{k}[[t]]$.

\begin{theorem}\label{thm:semi-classical-pseudo}
Let $(P = P_1 \oplus P_2, \ast)$ be a proto-twilled commutative $H$-pseudoalgebra and let $\ast_t = \sum_{i=0}^\infty t^i \ast_i$ with $\ast_0 = \ast$ be a formal associative deformation of it. Define a bilinear map $[\cdot \ast \cdot]: P \otimes P
\to H^{\otimes 2} \otimes_H P$ by
\[
 [a \ast b] := a \ast_1 b - (\sigma_{12} \otimes_H \mathrm{id})(b \ast_1 a),
 \quad \forall a, b \in P.
\]
Then $(P = P_1 \oplus P_2, \ast, [\cdot \ast \cdot])$ is a proto-twilled Poisson
$H$-pseudoalgebra.
Moreover, if $(P, \ast)$ is a quasi-twilled or twilled commutative pseudoalgebra with the associative deformation $\ast_t$ that makes $(P[[t]] \cong P_1[[t]] \oplus P_2[[t]], \ast_t )$ a quasi-twilled or twilled associative pseudoalgebra, then $(P,\ast. [.*.])$ is a quasi-twilled (resp.\ twilled) Poisson
$H$-pseudoalgebra.
\end{theorem}

\begin{theorem}\label{thm:preservation-defmap}
Let $(P = P_1 \oplus P_2, \ast)$ be a proto-twilled commutative $H$-pseudoalgebra
and let $r: P_2 \to P_1$ be a deformation map. Suppose there exists a formal
associative deformation $\ast_t = \sum_{i=0}^\infty t^i \ast_i$ of $(P, \ast)$ such
that the $\mathbf{k}[[t]]$-linear extension $r_{\mathbf{k}}: P_2[[t]] \to P_1[[t]]$, defined by
$r_{\mathbf{k}}(\sum_{i=0}^\infty u_i t^i) = \sum_{i=0}^\infty r(u_i) t^i$, is a deformation
map for the deformed proto-twilled associative $H$-pseudoalgebra $(P[[t]], \ast_t)$.
Then $r$ is a deformation map for the semi-classical proto-twilled Poisson
$H$-pseudoalgebra $(P, \ast, [\cdot \ast \cdot])$.
\end{theorem}

\begin{proof}
Since $r_{\mathbf{k}}$ is a deformation map for $(P[[t]], \ast_t)$, the graph $\mathrm{Gr}(r_{\mathbf{k}})
\subset P[[t]]$ is closed under $\ast_t$. For any $u, v \in P_2$, the elements
$(r(u), u) , (r(v), v)\in \mathrm{Gr}(r) \subset \mathrm{Gr}(r_{\mathbf{k}})$. By
closure under $\ast_t$, we have
\[
 (r(u), u) \ast_t (r(v), v) - (\sigma_{12} \otimes_H \mathrm{id}) (r(v), v) \ast_t (r(u), u) \in \mathrm{Gr}(r_{\mathbf{k}}).
\]
Expanding $\ast_t = \ast_0 + t \ast_1 + \mathcal{O}(t^2)$ 
we get that \begin{align*}
 t^0\Bigl( (r(u), u) \ast_0 (r(v), v) & - (\sigma_{12} \otimes_H \mathrm{id}) (r(v), v) \ast_0 (r(u), u)\Bigr)+ t \Bigl( (r(u), u) \ast_1 (r(v), v) \\&- (\sigma_{12} \otimes_H \mathrm{id})\bigl((r(v), v) \ast_1 (r(u), u)\bigr) \Bigr)
 + \mathcal{O}(t^2) \in \mathrm{Gr}(r_{\mathbf{k}}).
\end{align*} Since $\ast_0$ is pseudo-commutative, $t^0$ term will vanish. Dividing by $t$ and then assuming $t\to 0$ yields
\[
 [ (r(u), u) \ast_1 (r(v), v) ] \in \mathrm{Gr}(r).
\]
This shows that $\mathrm{Gr}(r)$ is closed under the pseudo-Lie bracket $[\cdot \ast \cdot]$.
Since $\mathrm{Gr}(r)$ is already closed under $\ast$ by hypothesis. Hence the result follows.
\end{proof}

As a direct consequence of Theorem~\ref{thm:preservation-defmap}, we obtain the following results for various operators.
\begin{corollary}\label{cor:semi-classical-operators}
In each of the following cases, if the $\mathbf{k}[[t]]$-linear extension of an operator preserves the associative deformation property, then the operator remains valid in the induced Poisson $H$-pseudoalgebra:
\begin{enumerate}[label=\textup{(\roman*)}]
 \item 
 Let $A$ and $B$ be commutative
 $H$-pseudoalgebras, and let $\phi: A \to B$ be an $H$-linear homomorphism.
 If $\phi_t: A[[t]] \to B[[t]]$ is a homomorphism between formal associative deformations $(A[[t]], \ast^A_t)$ and $(B[[t]], \ast^B_t)$, then $\phi$ is a Poisson homomorphism between the corresponding semi-classical Poisson $H$-pseudoalgebras.

 \item 
 Let $A$ be a commutative
 $H$-pseudoalgebra and $M$ a representation of $A$. If an $H$-linear map
 $D: A \to M$ extends to a derivation $D_t: A[[t]] \to M[[t]]$ for the deformed algebra and module, then $D$ is a Poisson derivation from the semi-classical Poisson $H$ pseudoalgebra $A$ to the semi-classical representation $M$.

 \item 
 Let $r: M \to A$ be a relative Rota--Baxter operator of weight $0$ with respect to a representation of a commutative $H$-pseudoalgebra $A$ on $M$. If the extension $r_t$ is a relative
 Rota--Baxter operator for the deformed algebra and module, then $r$ remains a relative Rota--Baxter operator of weight $0$ for the semi-classical Poisson $H$-pseudoalgebra $A$ and its induced representation.
 \item
 Suppose $A$ acts on a commutative $H$-pseudoalgebra $B$. If $r: B \to A$ (resp.\
 $D: A \to B$) is a relative Rota--Baxter operator of weight $1$ (resp.\ crossed
 homomorphism) whose formal extension preserves the respective operator identity
 for the deformed action, then $r$ (resp.\ $D$) is a relative Rota--Baxter operator
 of weight $1$ (resp.\ crossed homomorphism) for the semi-classical Poisson
 $H$-pseudoalgebras.

 \item 
 Let $r: A \to A$ be a Reynolds operator (resp.\ modified Rota--Baxter operator) on
 a commutative $H$-pseudoalgebra $A$. If $r_t$ preserves the respective operator
 identity for an associative deformation $(A[[t]], \ast_t)$, then $r$ is a Reynolds
 operator (resp.\ modified Rota--Baxter operator) on the corresponding semi-classical
 Poisson $H$-pseudoalgebra.
\end{enumerate}
\end{corollary}
\section{Cohomology of Deformation Maps}
\label{sec:cohomology} In this section, we develop the cohomology theory of a deformation map $r$ within the framework of proto-twilled Poisson $H$-pseudoalgebras. We define the cohomology of $r$ as the Flato--Gerstenhaber--Voronov (FGV) cohomology of the induced Poisson $H$-pseudoalgebra $(P_2)_r$ with coefficients in the representation $(P_1, \nu_r, \psi_r)$ constructed in Proposition~\ref{prop:induced-representation}. This construction unifies the cohomological frameworks of various well-known operators introduced in Section~\ref{sec:proto-twilled}, including Poisson homomorphisms, Poisson derivations, relative Rota--Baxter operators (of weights $0$ and $1$), crossed homomorphisms, twisted Rota--Baxter operators, Reynolds operators, and modified Rota--Baxter operators. The cohomology groups defined here will play a central role in developing deformation-theory of deformation maps, we left this study for future work.

\subsection*{The twisted proto-twilled structure}

Let $(P = P_1\oplus P_2, \ast, [\cdot\ast\cdot])$ be a
proto-twilled Poisson $H$-pseudoalgebra and $r: P_2\to P_1$ a
deformation map. Consider the $H$-linear automorphisms
\begin{equation}\label{eq:Id-rtilde}
 \mathrm{Id}+\widetilde{r}: P_1\oplus P_2 \to P_1\oplus P_2,
 \quad (x,u)\mapsto (x+r(u),u),
\end{equation}
with inverse $\mathrm{Id}-\widetilde{r}: (x,u)\mapsto(x-r(u),u)$.
We extend these maps to $H^{\otimes 2}\otimes_H(P_1\oplus P_2)$
via $\mathrm{id}_{H^{\otimes 2}}\otimes_H(\mathrm{Id}\pm\widetilde{r})$.
Using these
extensions, define a new Poisson $H$-pseudoalgebra structure
$(P = P_1\oplus P_2, \ast_r, [\cdot\ast_r\cdot])$ by
\begin{align}
 (x,u)\ast_r(y,v)
 &:= \bigl(\mathrm{id}_{H^{\otimes 2}}\otimes_H(\mathrm{Id}-\widetilde{r})\bigr)
 \bigl((\mathrm{Id}+\widetilde{r})(x,u)
 \ast (\mathrm{Id}+\widetilde{r})(y,v)\bigr),
 \label{eq:twisted-product}\\
 [(x,u)\ast_r(y,v)]
 &:= \bigl(\mathrm{id}_{H^{\otimes 2}}\otimes_H(\mathrm{Id}-\widetilde{r})\bigr)
 \bigl[(\mathrm{Id}+\widetilde{r})(x,u)
 \ast (\mathrm{Id}+\widetilde{r})(y,v)\bigr],
 \label{eq:twisted-bracket}
\end{align}
for $(x,u),(y,v)\in P_1\oplus P_2$. Since $\mathrm{Id}+\widetilde{r}$
is an $H$-linear automorphism, the twisted operations automatically
satisfy all Poisson $H$-pseudoalgebra axioms, making
$\mathrm{Id}+\widetilde{r}$ an isomorphism of Poisson $H$-pseudoalgebras
by construction.
\begin{proposition}\label{prop:twisted-quasi}
Let $(P = P_1\oplus P_2, \ast, [\cdot\ast\cdot])$ be a
proto-twilled Poisson $H$-pseudoalgebra and $r: P_2\to P_1$ a
deformation map. Then $(P_1\oplus P_2, \ast_r, [\cdot\ast_r\cdot])$
is a quasi-twilled Poisson $H$-pseudoalgebra with $P_2$ being a
Poisson $H$-pseudo-subalgebra.
\end{proposition}

\begin{proof}
Since $\mathrm{id}_{H^{\otimes 2}} \otimes_H (\mathrm{id}+\widetilde{r})$ is an $H$-linear automorphism of $H^{\otimes 2} \otimes_H (P_1\oplus P_2)$,
the operations $\ast_r$ and $[\cdot\ast_r\cdot]$ defined by Eqs.
\eqref{eq:twisted-product}--\eqref{eq:twisted-bracket} automatically inherit all Poisson $H$-pseudoalgebra axioms from the original structure.
To show that $(P_1\oplus P_2, \ast_r, [\cdot\ast_r\cdot])$ is quasi-twilled
with $P_2$ as a sub-pseudoalgebra, we verify that $\{0\}\oplus P_2$ is closed
under $\ast_r$ and $[\cdot\ast_r\cdot]$. For any $u,v\in P_2$, we compute:
\begin{align*}
 & (0,u)\ast_r(0,v)
 \\ &= \bigl(\mathrm{id}_{H^{\otimes 2}} \otimes_H (\mathrm{id}-\widetilde{r})\bigr) \bigl( (r(u),u) \ast (r(v),v) \bigr)\\&=
\bigl(\mathrm{id}_{H^{\otimes 2}} \otimes_H (\mathrm{id}-\widetilde{r})\bigr) \bigl(r(u)\ast_1 r(v) + \nu(u\otimes r(v)) + (\sigma_{12}\otimes_H\mathrm{id})\nu(v\otimes r(u))
 + \theta(u\otimes v),\\& \qquad u\ast_2 v + \mu(r(u)\otimes v)
 +(\sigma_{12}\otimes_H\mathrm{id}) \mu(r(v)\otimes u) + h(r(u)\otimes r(v))\bigr)
 \\&\overbrace{=}^{Eq. \eqref{eq:defmap1}}
\bigl(0, \ u\ast_2 v + \mu(r(u)\otimes v)+(\sigma_{12}\otimes_H\mathrm{id}) \mu(r(v)\otimes u) + h(r(u)\otimes r(v))\bigr)\\
&= (0, u\ast_r v) \in \{0\}\oplus P_2.
\end{align*}
An identical computation using the pseudo-bracket and Eq. \eqref{eq:defmap2} yields
\[
 [(0,u)\ast_r(0,v)] = (0, [u\ast_r v]) \in \{0\}\oplus P_2.
\]
Thus $\{0\}\oplus P_2$ is a Poisson $H$-pseudo-subalgebra, making $(P_1\oplus P_2, \ast, [\cdot\ast\cdot])$ a quasi-twilled Poisson $H$-pseudoalgebra.
\end{proof}
 The Poisson $H$-pseudoalgebra structure induced on $P_2$ from $(P_1\oplus P_2, \ast_r, [\cdot\ast_r\cdot])$ coincides with $(P_2)_r = (P_2, \ast_r, [\cdot\ast_r\cdot])$ from Proposition~\ref{prop:induced-Poisson}.

 \begin{proposition}\label{prop:induced-representation}Let $(P = P_1\oplus P_2, \ast, [\cdot\ast\cdot])$ be a proto-twilled Poisson $H$-pseudoalgebra and $r: P_2\to P_1$ a deformation map. Define maps $\nu_r, \psi_r: P_2\otimes P_1 \to H^{\otimes 2}\otimes_H P_1$ by\begin{align} \nu_r(u\otimes x) &:= \nu(u\otimes x) + r(u)\ast_1 x - (\mathrm{id}_{H^{\otimes 2}}\otimes_H r)\bigl((\sigma_{12}\otimes_Hid)\mu(x\otimes u) + h(r(u)\otimes x)\bigr),\label{eq:nu-r}\\\psi_r(u\otimes x) &:= \psi(u\otimes x) + [r(u)\ast_1 x] +(\mathrm{id}_{H^{\otimes 2}}\otimes_H r)\bigl((\sigma_{12} \otimes_H id)\rho(x\otimes u) + H(r(u)\otimes x)\bigr),\label{eq:psi-r}\end{align}for $u\in P_2$ and $x\in P_1$. Then $(P_1, \nu_r, \psi_r)$ is a representation of the induced Poisson $H$-pseudoalgebra $(P_2)_r = (P_2, \ast_r, [\cdot\ast_r\cdot])$.\end{proposition}
\begin{proof}
We have already seen that $(P_1 \oplus P_2, *_r, [\cdot *_r \cdot])$ is a quasi-twilled Poisson $H$-pseudoalgebra with $P_2$ being a Poisson $H$-pseudo-subalgebra of it (and the induced Poisson $H$-pseudoalgebra structure being $(P_2)_r$). Moreover, it follows that the Poisson $H$-pseudoalgebra $(P_2)_r$ has a representation on the space $P_1$ with the action maps $\bar{\nu}, \bar{\psi} : P_2 \otimes P_1 \to H^{\otimes 2} \otimes_H P_1$ given by
\begin{align*}
 &\bar{\nu}(u \otimes x) \\
 &:= \mathrm{pr}_1\big((0, u) *_r (x, 0)\big) \\
 &= \mathrm{pr}_1\Big(\big(\mathrm{id}_{H^{\otimes 2}} \otimes_H (\mathrm{Id} - \tilde{r})\big)\big((r(u), u) * (x, 0)\big)\Big) \\
 &= \mathrm{pr}_1\Big(\big(\mathrm{id}_{H^{\otimes 2}} \otimes_H (\mathrm{Id} - \tilde{r})\big)\big(r(u) *_1 x + \nu(u \otimes x),\; (\sigma_{12}\otimes_H\mathrm{id})\mu(x \otimes u) + h(r(u) \otimes x)\big)\Big) \\
 &= \mathrm{pr}_1\Big(r(u) *_1 x + \nu(u \otimes x) - (\mathrm{id}_{H^{\otimes 2}} \otimes_H r)\big((\sigma_{12}\otimes_H\mathrm{id})\mu(x \otimes u) + h(r(u) \otimes x)\big),\; \\&\qquad(\sigma_{12}\otimes_H\mathrm{id})\mu(x \otimes u) + h(r(u) \otimes x)\Big) \\
 &= r(u) *_1 x + \nu(u \otimes x) - (\mathrm{id}_{H^{\otimes 2}} \otimes_H r)\big((\sigma_{12}\otimes_H\mathrm{id})\mu(x \otimes u) + h(r(u) \otimes x)\big)\\& = \nu_r(u \otimes x)
\end{align*}
and
\begin{align*}
 &\bar{ \psi}(u \otimes x)
 \\&:= \mathrm{pr}_1\big[(0, u) *_r (x, 0)\big] \\
 &= \mathrm{pr}_1\Big(\big(\mathrm{id}_{H^{\otimes 2}} \otimes_H (\mathrm{Id} - \tilde{r})\big)\big[(r(u), u) * (x, 0)\big]\Big) \\
 &= \mathrm{pr}_1\Big(\big(\mathrm{id}_{H^{\otimes 2}} \otimes_H (\mathrm{Id} - \tilde{r})\big)\big([r(u) *_1 x] + \psi(u \otimes x),\; -(\sigma_{12} \otimes_H \mathrm{id})\rho(x \otimes u) + H(r(u) \otimes x)\big)\Big) \\
 &= \mathrm{pr}_1\Big([r(u) *_1 x] + \psi(u \otimes x) - (\mathrm{id}_{H^{\otimes 2}} \otimes_H r)\big(-(\sigma_{12} \otimes_H \mathrm{id})\rho(x \otimes u) + H(r(u) \otimes x)\big), \\
 &\qquad -(\sigma_{12} \otimes_H \mathrm{id})\rho(x \otimes u) + H(r(u) \otimes x)\Big) \\
 &= [r(u) *_1 x] + \psi(u \otimes x) - (\mathrm{id}_{H^{\otimes 2}} \otimes_H r)\big(-(\sigma_{12} \otimes_H \mathrm{id})\rho(x \otimes u) + H(r(u) \otimes x)\big)
 \\&= {\psi_r}(u \otimes x) ,
\end{align*}
for $u \in P_2$ and $x \in P_1$. This proves the result.
\end{proof}

\subsection{The cochain complex and cohomology of a deformation map}

By Proposition~\ref{prop:twisted-quasi}, $(P_1\oplus P_2, \ast_r,
[\cdot\ast_r\cdot])$ is quasi-twilled with $P_2$ a Poisson
$H$-pseudo-subalgebra. And, the Poisson $H$-pseudoalgebra
$(P_2)_r$ has a representation on $P_1$ given by
$(P_1, \nu_r, \psi_r)$ from
Proposition~\ref{prop:induced-representation}. We may therefore
consider the FGV pseudo-cochain complex of $(P_2)_r$ with
coefficients in $(P_1, \nu_r, \psi_r)$.

\begin{definition}\label{def:cohomology-defmap}
Let $(P = P_1\oplus P_2, \ast, [\cdot\ast\cdot])$ be a
proto-twilled Poisson $H$-pseudoalgebra and $r: P_2\to P_1$ a
deformation map. The \emph{cochain complex associated with $r$} is
the FGV pseudo-cochain complex
\[
 \bigl(C^\bullet_{\mathrm{pseudo}}((P_2)_r, P_1),\;
 \delta^{r,\mathrm{pseudo}}_{\mathrm{FGV}}\bigr),
\]
where
\[
 C^k_{\mathrm{pseudo}}((P_2)_r, P_1)
 = \bigoplus_{\substack{m+n=k\\m\neq 1}}
 C^{m,n}_{\mathrm{pseudo}}((P_2)_r, P_1),
\]
the coboundary map
$\delta^{r,\mathrm{pseudo}}_{\mathrm{FGV}} = \delta^{m,n}_{PH,r}
+ (-1)^m\delta^{m,n}_{PCE,r}$ uses the operations of $(P_2)_r$
and the representation maps $\nu_r$, $\psi_r$, and is given
explicitly on $f\in C^{m,n}_{\mathrm{pseudo}}((P_2)_r,P_1)$ by:
 \begin{align}
 &(\delta^{m,n}_{PH,r}\,f)
 \bigl((u_1\otimes\cdots\otimes u_{m+1})
 \otimes(v_1\wedge\cdots\wedge v_n)\bigr)
 \nonumber\\
 &= \nu_r(u_1\otimes f((u_2\otimes\cdots\otimes u_{m+1})
 \otimes(v_1\wedge\cdots\wedge v_n)))
 \nonumber\\
 &\quad + \sum_{i=1}^m (-1)^i\,
 f\bigl((u_1\otimes\cdots\otimes u_i\cdot_r u_{i+1}
 \otimes\cdots\otimes u_{m+1})
 \otimes(v_1\wedge\cdots\wedge v_n)\bigr)
 \nonumber\\
 &\quad + (-1)^{m+1}(\sigma_{1,m+1}\otimes_Hid)\nu_r(u_{m+1}
 \otimes f((u_1\otimes\cdots\otimes u_m)
 \otimes(v_1\wedge\cdots\wedge v_n))),
 \label{eq:cobdy-PH-r}
\end{align}
and
\begin{align}
 &(\delta^{m,n}_{PCE,r}\,f)
 \bigl((u_1\otimes\cdots\otimes u_m)
 \otimes(v_1\wedge\cdots\wedge v_{n+1})\bigr)
 \nonumber\\
 &= \sum_{i=1}^{n+1}(-1)^{i+1}
 (\sigma_{1,m+i}\otimes_H\mathrm{id})\,
 \psi_r(v_i\otimes f((u_1\otimes\cdots\otimes u_m)
 \otimes(v_1\wedge\cdots\hat{v}_i\cdots\wedge v_{n+1})))
 \nonumber\\
 &\quad - \sum_{j=1}^m(\sigma'_{i,j}\otimes_H\mathrm{id})\,
 f\bigl(([v_i\ast_r u_j]\otimes u_1\otimes\cdots\hat{u}_j
 \cdots\otimes u_m)
 \otimes(v_1\wedge\cdots\hat{v}_i\cdots\wedge v_{n+1})\bigr)
 \nonumber\\
 &\quad + \sum_{1\leq i<j\leq n+1}(-1)^{i+j}
 (\sigma''_{i,j}\otimes_H\mathrm{id})\,
 f\bigl((u_1\otimes\cdots\otimes u_m)
 \otimes(\{v_i,v_j\}_r\wedge v_1\wedge\cdots
 \hat{v}_i\cdots\hat{v}_j\cdots\wedge v_{n+1})\bigr),
 \label{eq:cobdy-PCE-r}
\end{align}
for $u_1,\ldots,u_{m+1},v_1,\ldots,v_{n+1}\in P_2$, with all
operations using $(P_2)_r$ and $(P_1,\nu_r,\psi_r)$, where $\sigma'_{i,j}((h_1\otimes \cdots\otimes h_j\otimes \cdots\otimes h_{m+i}\otimes\cdots\otimes h_{m+n+1})=
h_{m+i}\otimes h_j\otimes h_1\otimes\cdots\otimes \hat{h}_i\otimes\cdots\otimes \hat{h}_{m+i}\otimes\cdots\otimes h_{m+n+1}$ and $\sigma''_{i,j}(h_1\otimes\cdots\otimes h_{m+n+1})=h_1\otimes\cdots \otimes h_m\otimes h_{i+m}\otimes h_{j+m}\otimes h_{m+1}\otimes\cdots\otimes \hat{h}_{i+m}\otimes\cdots\otimes \hat{h}_{m+j}\otimes\cdots\otimes h_{m+n+1}$.

The corresponding cohomology groups are denoted
$H^k_{\mathrm{FGV}}((P_2)_r, P_1)_{\mathrm{pseudo}}$ and called
the \emph{cohomology groups of the deformation map $r$}. When
$H = \mathbf{k}$, these reduce to the cohomology groups of the
classical deformation map of \cite[Section 6]{DMS2025}.
\end{definition}

\subsection*{Cohomology of specific operators}

We now compute the cohomology groups of each operator unified as
a deformation map in Section~\ref{sec:proto-twilled}, by
identifying the induced Poisson $H$-pseudoalgebra $(P_2)_r$ and
the representation $(P_1,\nu_r,\psi_r)$ in each case.

\subsubsection*{Cohomology of Poisson homomorphisms}

Let $(P_1,\ast_1,[\cdot\ast_1 \cdot])$ and $(P_2,\ast_2,[\cdot\ast_2 \cdot])$
be Poisson $H$-pseudoalgebras and $\varphi: P_1\to P_2$ a
Poisson $H$-homomorphism. Recall  that $\varphi$ is a deformation map
in the direct product $(P_2\oplus P_1, \ast_{\mathrm{dir}},
[\cdot\ast\cdot]_{\mathrm{dir}})$, with $P_2$ playing the role
of $P_1^{\mathrm{new}}$ and $P_1$ playing the role of
$P_2^{\mathrm{new}}$ in Definition~\ref{def:deformation-map}.

The induced Poisson $H$-pseudoalgebra on $P_1$ (the second
component) is $(P_1)_\varphi = (P_1,\ast_1,[\cdot\ast_1 \cdot])$. The representation
of $(P_1)_\varphi$ on $P_2$ is given by maps
$\mu_\varphi,\rho_\varphi: (P_1)_\varphi \otimes P_2\to H^{\otimes 2}
\otimes_H P_2$ defined by
\begin{align*}
 \mu_\varphi(x\otimes u)
 &:= \varphi(x)\ast_2 u,\quad
 \rho_\varphi(x\otimes u)
 :=[ \varphi(x)\ast_2 u],&
\end{align*}
for $x\in (P_1)_\varphi$, $u\in P_2$. The FGV pseudo-cohomology of the
Poisson $H$-pseudoalgebra $(P_1,\ast_1,[\cdot\ast_1 \cdot])$ with
coefficients in the representation $(P_2,\mu_\varphi,\rho_\varphi)$:
\[
 H^k_{\mathrm{FGV}}(\varphi)_{\mathrm{pseudo}}
 := H^k_{\mathrm{FGV}}((P_1)_\varphi, P_2)_{\mathrm{pseudo}},
 \quad k\geq 0.
\]

\subsubsection*{Cohomology of Poisson derivations}

Let $(P,\ast,[\cdot\ast \cdot])$ be a Poisson $H$-pseudoalgebra,
$(M,\mu,\rho)$ a representation, and $D: P\to M$ a Poisson $H$-derivation. Recall from Example~\ref{ex:der} that $D$ is a deformation map in
the semidirect product $(M\oplus P,\ast_\rtimes,
[\cdot\ast\cdot]_\rtimes)$.
 In this case, the induced Poisson $H$-pseudoalgebra on $P$
 is $(P)_D = (P,\ast,[\cdot\ast \cdot])$
itself, since the semidirect product operations on $P$ are
unchanged. The representation of $(P)_D$ on $M$ is
$(M,\mu,\rho)$, the original representation and is independent
of $D$.

\begin{definition}\label{def:cohom-der}
The \emph{cohomology of the Poisson $H$-derivation
$D: P\to M$} is the FGV
pseudo-cohomology of the Poisson $H$-pseudoalgebra
$(P,\ast,[\cdot\ast \cdot])$ with coefficients in $(M,\mu,\rho)$:
\[
 H^k_{\mathrm{FGV}}(D)_{\mathrm{pseudo}}
 := H^k_{\mathrm{FGV}}(P,M)_{\mathrm{pseudo}},
 \quad k\geq 0.
\]
In particular, the cohomology of a Poisson derivation
$D$ is \emph{independent of $D$ itself}; it depends only on
the underlying Poisson $H$-pseudoalgebra $P$ and the
representation $M$.
\end{definition}

\subsubsection*{Cohomology of relative Rota--Baxter operators
of weight $0$}

Let $(P,\ast,[\cdot\ast \cdot])$ be a Poisson $H$-pseudoalgebra,
$(M,\mu,\rho)$ a representation, and $r: M\to P$ a relative
Rota--Baxter operator of weight $0$ (Example~\ref{ex:RBO-weight0}).

The induced Poisson $H$-pseudoalgebra on $M$ is
$(M)_r = (M,\ast_r,[\cdot\ast_r \cdot])$ with
\begin{align*}
 u\ast_r v
 &:= \mu(r(u)\otimes v)
 + (\sigma_{12}\otimes_H\mathrm{id}_M)\mu(r(v)\otimes u),\\
 [u\ast_r v]
 &:= \rho(r(u)\otimes v)
 - (\sigma_{12}\otimes_H\mathrm{id}_M)\rho(r(v)\otimes u),
\end{align*}
for $u,v\in M$. The representation of $(M)_r$ on $P$ is given
by maps $\nu_r,\psi_r: (M)_r\otimes P\to H^{\otimes 2}\otimes_H P$:
\begin{align*}
 \nu_r(u\otimes x)
 &:= r(u)\ast x
 - \bigl((\sigma_{12}\otimes_Hr)\mu(x\otimes u)\bigr),\\
 \psi_r(u\otimes x)
 &:= [r(u)\ast x]
 + \bigl((\sigma_{12}\otimes_Hr)\rho(x\otimes u)\bigr),
\end{align*}
for $u\in (M)_r$, $x\in P$.
The FGV pseudo-cohomology of
the induced Poisson $H$-pseudoalgebra $(M,\ast_r,[\cdot\ast_r \cdot])$
with coefficients in the representation $(P,\nu_r,\psi_r)$:
\[
 H^k_{\mathrm{FGV}}(r)_{\mathrm{pseudo}}
 := H^k_{\mathrm{FGV}}((M)_r, P)_{\mathrm{pseudo}},
 \quad k\geq 0.
\]
This is indeed the \emph{cohomology of the relative Rota--Baxter operator
$r: M\to P$ of weight $0$.}

 \subsubsection*{Cohomology of relative Rota--Baxter operators of weight $1$}

Let $(P_1, *_1, [\cdot *_1 \cdot])$ be a Poisson $H$-pseudoalgebra acting on another Poisson $H$-pseudoalgebra $(P_2, *_2, [\cdot *_2 \cdot])$ via the maps $\mu, \rho : P_1 \otimes P_2 \to H^{\otimes 2} \otimes_H P_2$ (see Example~\ref{ex:RBO-weight1}), and let $r: P_2 \to P_1$ be a relative Rota--Baxter operator of weight $1$.

The space $P_2$ inherits a new Poisson $H$-pseudoalgebra structure $(P_2)_r = (P_2, *_r, [\cdot *_r \cdot])$, whose pseudo-product and pseudo-bracket are respectively given by
\begin{align*}
 u *_r v &:= u *_2 v + \mu(r(u) \otimes v) +(\sigma_{12}\otimes_H\mathrm{id}) \mu(r(v) \otimes u), \\
 [u *_r v] &:= [u *_2 v] + \rho(r(u) \otimes v) - (\sigma_{12} \otimes_H \mathrm{id}_{P_2})\rho(r(v) \otimes u),
\end{align*}
for all $u, v \in P_2$.

This induced Poisson $H$-pseudoalgebra $(P_2)_r$ has a representation on the space $P_1$ with the action maps $\nu_r, \psi_r : (P_2)_r \otimes P_1 \to H^{\otimes 2} \otimes_H P_1$ given by
\begin{align*}
 \nu_r(u \otimes x) &:= r(u) *_1 x - (\sigma_{12} \otimes_H r)\bigl(\mu(x \otimes u)\bigr), \\
 \psi_r(u \otimes x) &:= [r(u) *_1 x] + (\sigma_{12} \otimes_H r)\bigl(\rho(x \otimes u)\bigr),
\end{align*}
for $u \in (P_2)_r$ and $x \in P_1$.
The FGV pseudo-cohomology of the induced Poisson $H$-pseudoalgebra $(P_2)_r$ with coefficients in the representation $(P_1, \nu_r, \psi_r)$:
\[
 H^k_{\mathrm{FGV}}(r)_{\mathrm{pseudo}} := H^k_{\mathrm{FGV}}((P_2)_r, P_1)_{\mathrm{pseudo}}, \quad k \geq 0.
\] is indeed the cohomology of the relative Rota--Baxter operator $r: P_2 \to P_1$ of weight $1$.

\subsubsection*{Cohomology of crossed homomorphisms}
Let $(P_1,\ast_1,[\cdot\ast_1 \cdot])$ act on $(P_2,\ast_2,[\cdot\ast_2 \cdot])$ via $(\mu,\rho)$, and $D: P_1\to P_2$ a relative crossed homomorphism given in Example~\ref{ex:crossed-hom}.
The induced Poisson $H$-pseudoalgebra on $P_1$ is
$(P_1)_D = (P_1,\ast_1,[\cdot\ast_1 \cdot])$ itself. This Poisson $H$-pseudoalgebra has a new representation on the space $P_2$ with the action maps $\mu_D, \rho_D : (P_1)_D \otimes P_2 \to H^{\otimes 2} \otimes_H P_2$ given by
\begin{align*} \mu_D(x \otimes u) &:= \mu(x \otimes u) + D(x) *_2 u, \\\rho_D(x \otimes u) &:= \rho(x \otimes u) + [D(x) *_2 u],\end{align*}for $x \in (P_1)_D$ and $u \in P_2$.

The FGV pseudo-cohomology of
$(P_1,\ast_1,[\cdot\ast_1 \cdot])$ with coefficients in the
representation $(P_2,\mu_D,\rho_D)$:
\[
 H^k_{\mathrm{FGV}}(D)_{\mathrm{pseudo}}
 := H^k_{\mathrm{FGV}}((P_1)_D, P_2)_{\mathrm{pseudo}},
 \quad k\geq 0.
\] is indeed the \emph{cohomology of the crossed homomorphism
$D: P_1\to P_2$} .

\subsubsection*{Cohomology of twisted Rota--Baxter operators}
Let $(P, *, [\cdot * \cdot])$ be a Poisson $H$-pseudoalgebra,
$(M, \mu, \rho)$ a representation,
$(h_0, H_0) \in Z^2_{\mathrm{FGV}}(P, M)_{\mathrm{pseudo}}$ a
Poisson pseudo $2$-cocycle, and $r: M \to P$ an
$(h_0, H_0)$-twisted Rota--Baxter operator, as given in Example~\ref{ex:twisted-RBO}.

The induced Poisson $H$-pseudoalgebra on $M$ is
$(M)_r = (M, *_r, [\cdot *_r \cdot])$ with
\begin{align*}
 u *_r v
 &:= \mu(r(u) \otimes v) + (\sigma_{12}\otimes_H\mathrm{id})\mu(r(v) \otimes u) + h_0(r(u), r(v)), \\
 [u *_r v]
 &:= \rho(r(u) \otimes v) - (\sigma_{12} \otimes_H \mathrm{id}_M)\rho(r(v) \otimes u) + H_0(r(u), r(v)),
\end{align*}
for $u, v \in M$. The representation of $(M)_r$ on $P$ is
given by $\nu_r, \psi_r: (M)_r \otimes P \to H^{\otimes 2} \otimes_H P$:
\begin{align*}
 \nu_r(u \otimes x)
 &:= r(u) * x - (\mathrm{id}_{H^{\otimes 2}} \otimes_H r)\bigl((\sigma_{12}\otimes_H\mathrm{id})\mu(x \otimes u) + h_0(r(u), x)\bigr), \\
 \psi_r(u \otimes x)
 &:= [r(u) * x] +(\mathrm{id}_{H^{\otimes 2}} \otimes_H r)\bigl((\sigma_{12} \otimes_H \mathrm{id}_M)\rho(x \otimes u) + H_0(r(u), x)\bigr),
\end{align*}
for $u \in (M)_r$, $x \in P$.
The FGV pseudo-cohomology of $(M)_r$ with
coefficients in $(P, \nu_r, \psi_r)$:
\[
 H^k_{\mathrm{FGV}}(r)_{\mathrm{pseudo}}
 := H^k_{\mathrm{FGV}}((M)_r, P)_{\mathrm{pseudo}},
 \quad k \geq 0.
\] is indeed the \emph{cohomology of the twisted Rota--Baxter operator
$r: M \to P$}.
\subsubsection*{Cohomology of Reynolds operators}

Let $(P, *, [\cdot * \cdot])$ be a Poisson $H$-pseudoalgebra and
$r: P \to P$ a Reynolds operator (Example~\ref{ex:reynolds}). The induced Poisson $H$-pseudoalgebra is
$(P)_r = (P, *_r, [\cdot *_r \cdot])$ with
\begin{align*}
 x *_r y
 &:= r(x) * y + x * r(y) - r(x) * r(y),\\
 [x *_r y]
 &:= [r(x) * y] + [x * r(y)] - [r(x) * r(y)],
\end{align*}
for $x, y \in P$. The representation of $(P)_r$ on $P$ is
given by $\nu_r, \psi_r: (P)_r \otimes P \to H^{\otimes 2} \otimes_H P$:
\begin{align*}
 \nu_r(x \otimes y)
 &:= r(x) * y - (\mathrm{id}_{H^{\otimes 2}} \otimes_H r)\bigl(x * y - r(x) * y\bigr),\\
 \psi_r(x \otimes y)
 &:= [r(x) * y] - (\mathrm{id}_{H^{\otimes 2}} \otimes_H r)\bigl([x * y] - [r(x) * y]\bigr),
\end{align*}
for $x \in (P)_r$ and $y \in P$.
The FGV pseudo-cohomology of $(P)_r$ with coefficients
in the representation $(P, \nu_r, \psi_r)$:
\[
 H^k_{\mathrm{FGV}}(r)_{\mathrm{pseudo}}
 := H^k_{\mathrm{FGV}}((P)_r, P)_{\mathrm{pseudo}},
 \quad k \geq 0.
\]is the \emph{cohomology of the Reynolds operator $r: P \to P$} .

\subsubsection*{Cohomology of modified Rota--Baxter operators}

Let $(P, *, [\cdot * \cdot])$ be a Poisson $H$-pseudoalgebra and $r: P \to P$ a modified Rota--Baxter operator
(Example~\ref{ex:modified-RBO}).

The induced Poisson $H$-pseudoalgebra is $(P)_r = (P, *_r, [\cdot *_r \cdot])$ with
\begin{align*}
 x *_r y
 &:= r(x) * y + x * r(y),\\
 [x *_r y]
 &:= [r(x) * y] + [x * r(y)],
\end{align*}
for $x, y \in P$. The representation of $(P)_r$ on $P$ is
given by $\nu_r, \psi_r: (P)_r \otimes P \to H^{\otimes 2} \otimes_H P$:
\begin{align*}
 \nu_r(x \otimes y)
 &:= r(x) * y - (\mathrm{id}_{H^{\otimes 2}} \otimes_H r)(x * y),\\
 \psi_r(x \otimes y)
 &:= [r(x) * y] - (\mathrm{id}_{H^{\otimes 2}} \otimes_H r)([x * y]),
\end{align*}
for $x \in (P)_r$ and $y \in P$.

The FGV pseudo-cohomology of $(P)_r$ with coefficients in the representation $(P, \nu_r, \psi_r)$:\[H^k_{\mathrm{FGV}}(r)_{\mathrm{pseudo}} := H^k_{\mathrm{FGV}}((P)_r, P)_{\mathrm{pseudo}}, \quad k \geq 0,\]
is the \emph{cohomology of the modified Rota--Baxter operator
$r: P \to P$}.
\begin{remark}\label{rem:cohom-unified}
The above constructions unify the cohomology theories of all eight operators. In each case, the cohomology is defined as the FGV pseudo-cohomology of an induced Poisson $H$-pseudoalgebra with coefficients in a corresponding representation. When $H = \mathbf{k}$, these groups recover the classical cohomology theories for Poisson algebras from \cite[Section 6]{DMS2025}. One can use the cohomology groups $H^k_{\mathrm{FGV}}(r)_{\mathrm{pseudo}}$
to study the formal one-parameter deformations of the operator $r$.
\end{remark}
\section{Inducibility of Poisson Automorphisms}\label{sec:inducibility-auto}

We study the inducibility problem for pairs of automorphisms of an abelian
extension of a Poisson $H$-pseudoalgebra, define a Wells map, and show the
obstruction to inducibility lies in $H^2_{\mathrm{FGV}}(P,M)$.

Let $H$ be a cocommutative Hopf algebra over a field $\mathbf{k}$ of
characteristic zero and let
\begin{equation}\label{eq:abelian-ext-pseudo}
0 \longrightarrow M \xrightarrow{\;i\;} E \xrightarrow{\;p\;} P \longrightarrow 0
\end{equation}
be an abelian extension of Poisson $H$-pseudoalgebra $(P,*,[\cdot*\cdot])$ by a representation $(M,\mu,\rho)$.

Let $\mathrm{Aut}_M(E)$ be the group of Poisson $H$-pseudoalgebra automorphisms
$\gamma$ of $E$ with $\gamma(M)\subseteq M$. For $\gamma\in\mathrm{Aut}_M(E)$,
the restriction $\gamma|_M$ is an $H$-linear automorphism of $M$; since $M$ is
trivial, $\gamma|_M$ automatically preserves both pseudo-operations, so
$\gamma|_M \in \mathrm{Aut}_H(M)$.

Fix an $H$-linear section $s:P\to E$ of $p$. For $\gamma\in\mathrm{Aut}_M(E)$
define $\underline{\gamma}:P\to P$ by $\underline{\gamma}(x) := p(\gamma(s(x)))$.
This is independent of the choice of $s$

 One checks directly, using
that $\gamma$ preserves $*_E$ and $[\cdot*_E\cdot]$ and that $p$ is a
homomorphism of Poisson $H$-pseudoalgebras, that
\[
(\mathrm{id}_{H^{\otimes 2}} \otimes_H \underline{\gamma})(x * y) = \underline{\gamma}(x) * \underline{\gamma}(y), \qquad
(\mathrm{id}_{H^{\otimes 2}} \otimes_H \underline{\gamma})([x * y]) = [\underline{\gamma}(x) * \underline{\gamma}(y)],
\]
so $\underline\gamma \in \mathrm{Aut}_{\mathrm{PPA}}(P)$. We thus obtain a group
homomorphism
\[
\tau : \mathrm{Aut}_M(E) \longrightarrow \mathrm{Aut}_H(M) \times \mathrm{Aut}_{\mathrm{PPA}}(P), \qquad
\tau(\gamma) = (\gamma|_M, \underline{\gamma}).
\]
A pair $(\beta,\alpha)$ is \emph{inducible} if it lies in $\mathrm{im}(\tau)$.

We aim in this section to find a necessary and sufficient condition for a pair of Poisson $H$-pseudolgebra automorphisms in $\mathrm{Aut}_H(M) \times \mathrm{Aut}_{\mathrm{PPA}}(P)$ to be inducible. It follows by the following result.

\begin{proposition}\label{prop:pseudo-inducible-nec}
If $(\beta, \alpha) \in \mathrm{Aut}_H(M) \times \mathrm{Aut}_{\mathrm{PPA}}(P)$ is
inducible, then for all $x \in P$, $v \in M$,
\begin{align}
(\mathrm{id}_{H^{\otimes 2}} \otimes_H \beta)(\mu(x \otimes v)) &= \mu(\alpha(x) \otimes \beta(v)), \label{eq:pseudo-comp-aut1} \\
(\mathrm{id}_{H^{\otimes 2}} \otimes_H \beta)(\rho(x \otimes v)) &= \rho(\alpha(x) \otimes \beta(v)). \label{eq:pseudo-comp-aut2}
\end{align}
\end{proposition}

\begin{proof}
Let $\gamma\in\mathrm{Aut}_M(E)$ realize $(\beta,\alpha)$. For $x\in P$, $v\in M$,
\begin{align*}
(\mathrm{id}_{H^{\otimes 2}} \otimes_H \beta)(\mu(x \otimes v))
&= (\mathrm{id}_{H^{\otimes 2}} \otimes_H \gamma)\big(s(x) *_E v\big)
= \gamma(s(x)) *_E  \beta(v).
\end{align*}
Since $\gamma(s(x)) - s(\alpha(x)) \in \ker p = \mathrm{im}(i)\cong M$ and $M$ is trivial, replacing
$\gamma(s(x))$ by $s(\alpha(x))$ does not change the product with $\beta(v)$;
hence the right-hand side equals $s(\alpha(x))*_E \beta(v) = \mu(\alpha(x)\otimes\beta(v))$,
yielding Eq. \eqref{eq:pseudo-comp-aut1}. The identical argument with $*_E$ replaced by
$[\cdot*_E\cdot]$ yields Eq. \eqref{eq:pseudo-comp-aut2}.
\end{proof}
Let $C_{\mu,\rho} := \big\{ (\beta,\alpha) \in \mathrm{Aut}_H(M)\times\mathrm{Aut}_{\mathrm{PPA}}(P)
\ \big|\ \text{Eqs. } \eqref{eq:pseudo-comp-aut1}, \eqref{eq:pseudo-comp-aut2} \text{ hold} \big\},$ be a subgroup of $\mathrm{Aut}_H(M)\times\mathrm{Aut}_{\mathrm{PPA}}(P)$. For
$(\beta,\alpha)\in C_{\mu,\rho}$ and $(h,B) \in C^{2,0}_{\mathrm{pseudo}}(P,M)\oplus C^{0,2}_{\mathrm{pseudo}}(P,M)$, define
\begin{align*}
h^{(\beta,\alpha)}(x,y) &:= (\mathrm{id}_{H^{\otimes 2}}\otimes_H\beta)\big(h(\alpha^{-1}(x),\alpha^{-1}(y))\big), \\
B^{(\beta,\alpha)}(x,y) &:= (\mathrm{id}_{H^{\otimes 2}}\otimes_H\beta)\big(B(\alpha^{-1}(x),\alpha^{-1}(y))\big).
\end{align*}

\begin{proposition}\label{prop:twisted-cocycle}
If $(h,B)$ is a Poisson pseudo $2$-cocycle, so is $(h^{(\beta,\alpha)}, B^{(\beta,\alpha)})$,
and cohomologous cocycles yield cohomologous twisted cocycles.
\end{proposition}

\begin{proof}
(i) Since $(h,B)$ is a Poisson pseudo $2$-cocycle, $h$ is symmetric, $B$ is
skew-symmetric, and the Harrison, Chevalley--Eilenberg, and Leibniz identities
hold. It is immediate that $h^{(\beta,\alpha)}$ is symmetric and
$B^{(\beta,\alpha)}$ is skew-symmetric. Replacing $x,y,z$ by
$\alpha^{-1}(x),\alpha^{-1}(y),\alpha^{-1}(z)$ in these three identities for
$(h,B)$, applying $\mathrm{id}_{H^{\otimes 2}}\otimes_H\beta$ throughout, and
using Eqs. \eqref{eq:pseudo-comp-aut1}, \eqref{eq:pseudo-comp-aut2} together with
$(\mathrm{id}_{H^{\otimes 2}}\otimes_H \alpha)(a*b)=\alpha(a)*\alpha(b)$, $(\mathrm{id}_{H^{\otimes 2}}\otimes_H \alpha)([a*b])=[\alpha(a)*\alpha(b)]$, yields
precisely the corresponding identities for $(h^{(\beta,\alpha)},B^{(\beta,\alpha)})$.
Hence $(h^{(\beta,\alpha)},B^{(\beta,\alpha)})$ is a Poisson pseudo $2$-cocycle.

(ii) Since $(h,B)$ and $(h',B')$ are cohomologous, there is
$\varphi\in\mathrm{Hom}_H(P,M)$ with
\begin{align*}
h(x,y)-h'(x,y) &= \mu(x\otimes\varphi(y)) + ((12)\otimes_H\mathrm{id})\mu(y\otimes\varphi(x)) - (\mathrm{id}_{H^{\otimes2}}\otimes_H\varphi)(x*y),\\
B(x,y)-B'(x,y) &= \rho(x\otimes\varphi(y)) - ((12)\otimes_H\mathrm{id})\rho(y\otimes\varphi(x)) - (\mathrm{id}_{H^{\otimes2}}\otimes_H\varphi)([x*y]).
\end{align*}
Applying $\mathrm{id}_{H^{\otimes2}}\otimes_H\beta$ to both sides at
$\alpha^{-1}(x),\alpha^{-1}(y)$ and using Eq. \eqref{eq:pseudo-comp-aut1} gives
\begin{align*}
h^{(\beta,\alpha)}(x,y)-h'^{(\beta,\alpha)}(x,y)
&= \mu(x\otimes\beta\varphi\alpha^{-1}(y)) + ((12)\otimes_H\mathrm{id})\mu(y\otimes\beta\varphi\alpha^{-1}(x)) \\
&\quad - (\mathrm{id}_{H^{\otimes2}}\otimes_H\beta\varphi\alpha^{-1})(x*y),
\end{align*}
Using $(\mathrm{id}_{H^{\otimes 2}}\otimes_H \alpha^{-1} )(x*y)=\alpha^{-1}(x)*\alpha^{-1}(y)$. Likewise, using
Eq. \eqref{eq:pseudo-comp-aut2},
\begin{align*}
 &B^{(\beta,\alpha)}(x,y)-B'^{(\beta,\alpha)}(x,y)
\\&= \rho(x\otimes\beta\varphi\alpha^{-1}(y)) - ((12)\otimes_H\mathrm{id})\rho(y\otimes\beta\varphi\alpha^{-1}(x))
- (\mathrm{id}_{H^{\otimes2}}\otimes_H\beta\varphi\alpha^{-1})([x*y]),
\end{align*}
for all $x,y\in P$. Writing $\psi:=\beta\varphi\alpha^{-1}\in\mathrm{Hom}_H(P,M)$,
these are exactly the coboundary identities for $\psi$. Hence
$(h^{(\beta,\alpha)},B^{(\beta,\alpha)})$ and $(h'^{(\beta,\alpha)},B'^{(\beta,\alpha)})$
are cohomologous Poisson pseudo $2$-cocycles.
\end{proof}
Consequently there is a well-defined map
\[
\Psi : C_{\mu,\rho} \to \mathrm{End}\big(H^2_{\mathrm{FGV}}(P,M)\big), \qquad
\Psi(\beta,\alpha)[(h,B)] := \big[(h^{(\beta,\alpha)}-h,\ B^{(\beta,\alpha)}-B)\big].
\]

Let $(h,B)\in Z^2_{\mathrm{FGV}}(P,M)$ be the cocycle attached to Eq.
\eqref{eq:abelian-ext-pseudo} via a fixed section $s$, i.e.
\begin{align}
s(x)*_E s(y) &= (\mathrm{id}_{H^{\otimes2}}\otimes_H s)(x*y) + h(x,y), \label{eq:cocycle-assoc}\\
[s(x)*_E s(y)] &= (\mathrm{id}_{H^{\otimes2}}\otimes_H s)([x*y]) + B(x,y). \label{eq:cocycle-lie}
\end{align}
Define the \emph{Wells map}
\[
W : C_{\mu,\rho} \longrightarrow H^2_{\mathrm{FGV}}(P,M), \qquad
W(\beta,\alpha) := \big[(h^{(\beta,\alpha)}-h,\ B^{(\beta,\alpha)}-B)\big].
\]

\begin{lemma}
$W$ is independent of the choice of section $s$.
\end{lemma}
\begin{proof}
If $s'$ is another section, its cocycle $(h',B')$ is cohomologous to $(h,B)$ by the standard classification of abelian extensions, and by Proposition~\ref{prop:twisted-cocycle}
$(h'^{(\beta,\alpha)}-h', B'^{(\beta,\alpha)}-B')$ is cohomologous to
$(h^{(\beta,\alpha)}-h, B^{(\beta,\alpha)}-B)$, so the two choices give the same
class in $H^2_{\mathrm{FGV}}(P,M)$.
\end{proof}

\begin{theorem}\label{thm:pseudo-inducibility-aut}
$(\beta,\alpha)$ is inducible if and only if $(\beta,\alpha)\in C_{\mu,\rho}$ and
$W(\beta,\alpha)=0$.
\end{theorem}

\begin{proof}
($\Rightarrow$) Let $\gamma\in\mathrm{Aut}_M(E)$ with $\tau(\gamma)=(\beta,\alpha)$.
Necessity of $(\beta,\alpha)\in C_{\mu,\rho}$ is Proposition~\ref{prop:pseudo-inducible-nec}.
Define $\varphi(x) := \gamma(s(x)) - s(\alpha(x)) \in M$; this is
well defined since $p(\gamma(s(x))) = \underline{\gamma}(x) = \alpha(x) = p(s(\alpha(x)))$,
so $\gamma(s(x))-s(\alpha(x)) \in \ker p$. Applying $\gamma$ to
Eq. \eqref{eq:cocycle-assoc} and using $\gamma(s(x)) = s(\alpha(x))+\varphi(x)$
together with $\gamma|_M=\beta$ gives, after a direct expansion using the cocycle conditions,
\[
h^{(\beta,\alpha)}(x,y) - h(x,y) = \mu(x\otimes\varphi(y)) + (\sigma_{12}\otimes_H\mathrm{id}_M)\mu(y\otimes\varphi(x)) - (\mathrm{id}_{H^{\otimes2}}\otimes_H\varphi)(x*y),
\]
and similarly for $B$ using Eq. \eqref{eq:cocycle-lie}. Thus
$(h^{(\beta,\alpha)}-h,\ B^{(\beta,\alpha)}-B) = \delta^{\mathrm{pseudo}}_{\mathrm{FGV}}(\varphi)$
is a coboundary, so $W(\beta,\alpha)=0$.

($\Leftarrow$) Suppose $(\beta,\alpha)\in C_{\mu,\rho}$ and $W(\beta,\alpha)=0$,
witnessed by $\varphi\in\mathrm{Hom}_H(P,M)$ satisfying the two displayed
identities above. Define $\gamma:E\to E$ by
\[
\gamma(s(x)+v) := s(\alpha(x)) +  \beta(v)+\varphi(x), \qquad x\in P,\ v\in M.
\]
Then $\gamma$ is $H$-linear and bijective (with inverse built from
$\alpha^{-1},\beta^{-1}$ and $-\beta^{-1}\varphi\alpha^{-1}$). Using Eqs.
\eqref{eq:pseudo-comp-aut1}, \eqref{eq:pseudo-comp-aut2}, the defining identities for $\varphi$, and Eqs. \eqref{eq:cocycle-assoc}, \eqref{eq:cocycle-lie}, one checks
directly that $(\mathrm{id}_{H^{\otimes2}}\otimes_H\gamma)(u*_E w) = \gamma(u)*_E\gamma(w)$ and
$[\gamma(u)*_E\gamma(w)] = (\mathrm{id}_{H^{\otimes2}}\otimes_H\gamma)([u*_E w])$ for $u,w\in E$. Hence
$\gamma\in\mathrm{Aut}_M(E)$, and by construction $\gamma|_M=\beta$,
$\underline{\gamma}=\alpha$, so $\tau(\gamma)=(\beta,\alpha)$.
\end{proof}

\begin{theorem}[Wells exact sequence for Poisson automorphisms]\label{thm:wells-seq-aut}
There is an exact sequence of groups
\[
1 \longrightarrow \mathrm{Aut}_{M,P}(E) \xrightarrow{\;\iota\;} \mathrm{Aut}_M(E) \xrightarrow{\;\tau\;} C_{\mu,\rho} \xrightarrow{\;W\;} H^2_{\mathrm{FGV}}(P,M)_{\mathrm{pseudo}},
\]
where $\mathrm{Aut}_{M,P}(E) := \{\gamma\in\mathrm{Aut}_M(E) \mid \tau(\gamma)=(\mathrm{id}_M,\mathrm{id}_P)\}$.
\end{theorem}

\begin{proof}
\noindent\textit{Exactness at $\mathrm{Aut}_M(E)$.} By definition, $\mathrm{Aut}_{M,P}(E)=\ker\tau$, and $\iota$ is the inclusion map, so exactness at this term is immediate.

\noindent\textit{Exactness at $C_{\mu,\rho}$.} If $(\beta,\alpha)=\tau(\gamma)$ for some $\gamma\in\mathrm{Aut}_M(E)$, then $(\beta,\alpha)$ is inducible. Thus $(\beta,\alpha)\in C_{\mu,\rho}$ by Proposition~\ref{prop:pseudo-inducible-nec} and $W(\beta,\alpha)=0$ by the forward direction of Theorem~\ref{thm:pseudo-inducibility-aut}. This shows $\mathrm{im}(\tau)\subseteq\ker W$. Conversely, if $(\beta,\alpha)\in C_{\mu,\rho}$ and $W(\beta,\alpha)=0$, then $(\beta,\alpha)$ is inducible by the reverse direction of Theorem~\ref{thm:pseudo-inducibility-aut}, which means $(\beta,\alpha)\in\mathrm{im}(\tau)$. Hence $\ker W = \mathrm{im}(\tau)$.
\end{proof}
\section{Inducibility of Poisson Derivations}\label{sec:inducibility-der}

In this section, we study the inducibility problem for a pair of
Poisson $H$-derivations in a given abelian extension of a
Poisson $H$-pseudoalgebra by a representation. We show that the
obstruction to inducibility is measured by a Wells-type map taking
values in the second Poisson pseudo-cohomology group, and we derive
an exact sequence connecting the relevant derivation spaces.

Throughout this section, let
\begin{equation}\label{eq:abelian-ext-sec5}
 0 \longrightarrow M \xrightarrow{\;i\;} E
 \xrightarrow{\;p\;} P \longrightarrow 0
\end{equation}
be a fixed abelian extension of the Poisson $H$-pseudoalgebra
$(P, \ast, [\cdot\ast\cdot])$ by a representation $(M, \mu, \rho)$,
as in the previous section. Recall that $M$ is endowed with
trivial pseudo-operations and the induced $P$-action on $M$ coincides
with $(M,\mu,\rho)$.

Let $(h_0, B_0)$ be the Poisson pseudo $2$-cocycle corresponding to
the abelian extension \eqref{eq:abelian-ext-sec5} induced by a
fixed $H$-linear section $s: P\to E$ of $p$, so that for $x,y\in P$
\begin{align*}
 h_0(x,y) &:= s(x)\ast_E s(y) - (\mathrm{id}_{H^{\otimes 2}}\otimes_H s)(x\ast y),
 \\
 B_0(x,y) &:= [s(x)\ast_E s(y)] - (\mathrm{id}_{H^{\otimes 2}}\otimes_H s)([x\ast y]),
\end{align*}
Define
\begin{equation}\label{eq:DerM-E}
 \mathrm{PDer}_M(E)
 := \bigl\{d: E \to E
 \;\big|\; d \text{ is a Poisson } H\text{-derivation
 on } E
 \text{ with } d(M)\subseteq M\bigr\},
\end{equation}
the space of all Poisson $H$-derivations on $E$ that
preserve the $H$-submodule $M$. For any $d\in\mathrm{PDer}_M(E)$, the restriction $d|_M := d\circ i: M\to M$ is a Poisson $H$-derivation
 on $M$. Moreover, for any $H$-linear section $s: P\to E$, define
 $\overline{d}: P\to P$ by
 \begin{equation}\label{eq:dbar-der}
 \overline{d}(x)
 := p(d(s(x))),
 \quad x\in P.
 \end{equation}
\begin{lemma}\label{lem:dbar-der-welldefined}
The map $\overline{d} := p \circ d \circ s$ defined in Eq. \eqref{eq:dbar-der} does not
depend on the choice of section $s$, and
$\overline{d}\in\mathrm{PDer}(P)$ is a Poisson $H$-derivation on $P$.
\end{lemma}

\begin{proof}
To prove our first assumption, we suppose that $s'$ is another $H$-linear section of $p$. Then
$(s'-s)(x)\in\ker(p) = \mathrm{im}(i)\cong M$ for all $x\in P$. Since $d(M)\subseteq M$, we have $d((s'-s)(x))\in M$. As $p|_M = 0$, it follows that
$p(d((s'-s)(x))) = 0$, hence $p \circ d \circ s' = p \circ d \circ s$. Thus $\overline{d}$ is well-defined.

Next, we show that $\overline{d}$ is a Poisson derivation on $P$.
For the associative pseudo-product, we compute:
\begin{align*}
 & (\mathrm{id}_{H^{\otimes 2}}\otimes_H \overline{d}) (x \ast y)
 \\ &= (\mathrm{id}_{H^{\otimes 2}}\otimes_H p\circ d\circ s) (x \ast y) \\
 &= (\mathrm{id}_{H^{\otimes 2}}\otimes_H p) \Big( (\mathrm{id}_{H^{\otimes 2}}\otimes_H d) \big( (\mathrm{id}_{H^{\otimes 2}}\otimes_H s)(x \ast y) \big) \Big) \\
 &= (\mathrm{id}_{H^{\otimes 2}}\otimes_H p) \Big( (\mathrm{id}_{H^{\otimes 2}}\otimes_H d) \big( s(x)\ast_E s(y) - h_0(x,y) \big) \Big) \\
 &= (\mathrm{id}_{H^{\otimes 2}}\otimes_H p) \Big( (\mathrm{id}_{H^{\otimes 2}}\otimes_H d)(s(x)\ast_E s(y)) \Big) \quad (\text{since } h_0(x,y)\in H^{\otimes 2}\otimes_H M \text{ and } p|_M=0) \\
 &= (\mathrm{id}_{H^{\otimes 2}}\otimes_H p) \Big( d(s(x)) \ast_E s(y) + (s(x) \ast_E d(s(y))) \Big) \\
 &= p(d(s(x))) \ast_P p(s(y)) + \Big( p(s(x)) \ast_P p(d(s(y))) \Big) \\
 &= \overline{d}(x) \ast_P y + (x \ast_P \overline{d}(y)).
\end{align*}
An identical computation using the Lie pseudo-bracket yields
\[
(\mathrm{id}_{H^{\otimes 2}}\otimes_H \overline{d})[x \ast y] = [\overline{d}(x) \ast y] + [x \ast \overline{d}(y)].
\]
Hence $\overline{d}\in\mathrm{PDer}(P)$.
\end{proof}
By Lemma~\ref{lem:dbar-der-welldefined}, there is a well-defined
map
\begin{equation}\label{eq:eta-der}
 \eta: \mathrm{PDer}_M(E) \longrightarrow
 \mathrm{PDer}(M)\times\mathrm{PDer}(P),
 \quad
 \eta(d) := \bigl(d|_M,\,\overline{d}\bigr).
\end{equation}

\begin{definition}\label{def:inducible-der}
A pair $(d_M, d_P)\in\mathrm{PDer}(M)\times\mathrm{PDer}(P)$
of Poisson $H$-derivations is said to be \emph{inducible}
if it lies in the image of $\eta$, i.e., if there exists
$d\in\mathrm{PDer}_M(E)$ such that $d|_M = d_M$ and
$\overline{d} = d_P$.
\end{definition}

Next, our aim in this subsection is to find a necessary and
sufficient condition under which a pair of Poisson derivations is inducible. For this, we will present a
Wells-type map in the present context and show that a pair of Poisson derivations is inducible if and only
if its image under this new Wells-type map vanishes identically. We start with the following result.
\begin{proposition}\label{prop:necessary-der}
Let \eqref{eq:abelian-ext-sec5} be an abelian extension of the Poisson
$H$-pseudoalgebra $(P,\ast,[\cdot\ast\cdot])$ by the representation $(M,\mu,\rho)$.
If the pair $(d_M,d_P)\in\mathrm{PDer}(M)\times\mathrm{PDer}(P)$ is inducible, then for all $x\in P$ and $v\in M$, the following identities hold:
\begin{align}
 (\mathrm{id}_{H^{\otimes 2}}\otimes_H d_M)(\mu(x\otimes v))
 &= \mu(d_P(x)\otimes v)
 + \,\mu(x\otimes d_M(v)),
 \label{eq:der-compat1}\\
 (\mathrm{id}_{H^{\otimes 2}}\otimes_H d_M)(\rho(x\otimes v))
 &= \rho(d_P(x)\otimes v)
 + \,\rho(x\otimes d_M(v)).
 \label{eq:der-compat2}
\end{align}
\end{proposition}

\begin{proof}
Since $(d_M, d_P)$ is an inducible pair, there exists a Poisson $H$-derivation $d \in \mathrm{PDer}_M(E)$ such that $d|_M = d_M$ and $p \circ d \circ s = d_P$ (here $s$ is any arbitrary section). Hence for any $x \in P$ and $v \in M$, identifying $M$ with its image in $E$, we have
\begin{align*}
 (\mathrm{id}_{H^{\otimes 2}} \otimes_H d_M)(\mu(x \otimes v))
 &= (\mathrm{id}_{H^{\otimes 2}} \otimes_H d)(s(x) *_E v) \\
 &= d(s(x)) *_E v + (s(x) *_E d(v)) \\
 &= s(d_P(x)) *_E v +(s(x) *_E d_M(v)) \\
 &= \mu(d_P(x) \otimes v) + \mu(x \otimes d_M(v)),
\end{align*}
and similarly,
\begin{align*}
 (\mathrm{id}_{H^{\otimes 2}} \otimes_H d_M)(\rho(x \otimes v))
 &= (\mathrm{id}_{H^{\otimes 2}} \otimes_H d)[s(x) *_E v] \\
 &= [d(s(x)) *_E v] + [s(x) *_E d(v)] \\
 &= [s(d_P(x)) *_E v] + [s(x) *_E d_M(v)] \\
 &= \rho(d_P(x) \otimes v) +\rho(x \otimes d_M(v)).
\end{align*}
In the third equality of both the above calculations, we have used that $(d \circ s - s \circ d_P)(x) \in \ker(p) = \mathrm{im}(i) \cong M$ and $M$ has trivial pseudo-operations. This proves the result.
\end{proof}

Define the \emph{compatibility subspace}
\begin{equation}\label{eq:Dmu-rho}
 \mathcal{D}_{\mu,\rho}
 := \bigl\{(d_M,d_P)\in\mathrm{PDer}(M)\times\mathrm{PDer}(P)
 \;\big|\;
 \text{conditions \eqref{eq:der-compat1}--\eqref{eq:der-compat2}
 hold}\bigr\}.
\end{equation}
By Proposition~\ref{prop:necessary-der}, the image of $\eta$ is
contained in $\mathcal{D}_{\mu,\rho}$.

\begin{lemma}\label{lem:Dmu-rho-Lie}
The space $\mathcal{D}_{\mu,\rho}$ has a Lie algebra structure
with the componentwise pseudo bracket.
\end{lemma}

\begin{proof}
We verify that if $(d_M,d_P)$ and $(d_M',d_P')$ both lie in
$\mathcal{D}_{\mu,\rho}$, then so does
$([d_M*d_M'],[d_P*d_P'])$. Expanding the action of the commutator on $\mu(x\otimes v)$:
\begin{align*}
 &(\mathrm{id}_{H^{\otimes 2}}\otimes_H d_M)\bigl((\mathrm{id}_{H^{\otimes 2}}\otimes_H d_M')(\mu(x\otimes v))\bigr) \\
 &\quad= (\mathrm{id}_{H^{\otimes 2}}\otimes_H d_M)\bigl(\mu(d_P'(x)\otimes v) + \mu(x\otimes d_M'(v))\bigr) \\
 &\quad= \mu(d_P(d_P'(x))\otimes v) +\mu(d_P'(x)\otimes d_M(v)) \\
 &\qquad +\Big(\mu(d_P(x)\otimes d_M'(v)) + (\sigma_{12}\otimes_H\mathrm{id}_M)\mu(x\otimes d_M(d_M'(v)))\Big) \\
 &\quad= \mu(d_P d_P'(x)\otimes v) + \mu(d_P'(x)\otimes d_M(v)) \\
 &\qquad + \mu(d_P(x)\otimes d_M'(v)) + \mu(x\otimes d_M d_M'(v)).
\end{align*}

Subtracting the symmetric expression obtained by swapping $(d_M, d_P)$ and $(d_M', d_P')$, the two cross-terms involving mixed derivatives cancel identically. We are left with
\begin{align*}
 (\mathrm{id}_{H^{\otimes 2}}\otimes_H [d_M*d_M'])(\mu(x\otimes v))
 = \mu([d_P*d_P'](x)\otimes v)
 +
 \mu(x\otimes [d_M*d_M'](v)),
\end{align*}
which is precisely Eq. \eqref{eq:der-compat1}. The proof for Eq. \eqref{eq:der-compat2} is identical. The Jacobi identity holds automatically .
\end{proof}
For any $(d_M,d_P)\in\mathcal{D}_{\mu,\rho}$ and Poisson pseudo-$2$-cocycle $(h,B)$, define new maps $h_{(d_M,d_P)}: P \otimes P \to H^{\otimes 2} \otimes_H M$ and $B_{(d_M,d_P)}: \wedge^2 P \to H^{\otimes 2} \otimes_H M$ by
\begin{align}
 h_{(d_M,d_P)}(x,y)
 &:= (\mathrm{id}_{H^{\otimes 2}}\otimes_H d_M)(h(x,y)) - h(d_P(x),y)- \,h(x,d_P(y)),
 \label{eq:h-der-action}\\
 B_{(d_M,d_P)}(x,y)
 &:= (\mathrm{id}_{H^{\otimes 2}}\otimes_H d_M)(B(x,y)) - B(d_P(x),y)- \,B(x,d_P(y)).
 \label{eq:B-der-action}
\end{align}
\begin{proposition}\label{prop:cocycle-der-action}
Let $(d_M,d_P)\in\mathcal{D}_{\mu,\rho}$.
\begin{enumerate}[label=(\roman*)]
 \item If $(h ,B)$ is a Poisson pseudo-$2$-cocycle, then so is $(h_{(d_M,d_P)},B_{(d_M,d_P)})$.
 \item If $(h,B)$ and $(h', B')$ are cohomologous, then their twisted counterparts are also cohomologous.
\end{enumerate}
\end{proposition}

\begin{proof}
(i) Note that $(h, B)$ is a Poisson pseudo $2$-cocycle implies that the pseudo-Harrison, pseudo-Chevalley--Eilenberg, and pseudo-Leibniz identities hold. First, we observe that the map $h_{(d_M,d_P)}$ is pseudo-commutative and for any $x, y, z \in P$,
\begin{align*}
 &\mu(x\otimes h_{(d_M,d_P)}(y,z)) - h_{(d_M,d_P)}(x*y, z) + h_{(d_M,d_P)}(x, y*z) - ((123)\otimes_H\mathrm{id}_M)\mu(z\otimes h_{(d_M,d_P)}(x,y)) \\
 &= \mu\bigl(x\otimes [(\mathrm{id}_{H^{\otimes 2}}\otimes_H d_M)h(y,z) - h(d_P(y),z) - h(y,d_P(z))]\bigr) \\
 &\quad - [(\mathrm{id}_{H^{\otimes 2}}\otimes_H d_M)h(x*y, z) - h((\mathrm{id}_{H^{\otimes 2}}\otimes_H d_P)(x*y),z) - h(x*y,d_P(z))] \\
 &\quad + [(\mathrm{id}_{H^{\otimes 2}}\otimes_H d_M)h(x, y*z) - h(d_P(x),y*z) - h(x,(\mathrm{id}_{H^{\otimes 2}}\otimes_H d_P)(y*z))] \\
 &\quad - ((123)\otimes_H\mathrm{id}_M)\mu\bigl(z\otimes [(\mathrm{id}_{H^{\otimes 2}}\otimes_H d_M)h(x,y) - h(d_P(x),y) - h(x,d_P(y))]\bigr)\\
&= (\mathrm{id}_{H^{\otimes 2}}\otimes_H d_M)\bigl[\mu(x\otimes h(y,z)) - h(x*y,z) + h(x,y*z) - \mu(z\otimes h(x,y))\bigr] \\
 &\quad - \bigl[\mu(d_P(x)\otimes h(y,z)) - h(d_P(x)*y,z) + h(d_P(x),y*z) - ((123)\otimes_H\mathrm{id}_M)\mu(z\otimes h(d_P(x),y))\bigr] \\
 &\quad - \bigl[\mu(x\otimes h(y,d_P(z))) - h((\mathrm{id}_{H^{\otimes 2}}\otimes_H d_P)(x*y),d_P(z)) + h(x,(\mathrm{id}_{H^{\otimes 2}}\otimes_H d_P)(y*z))\\&\quad- ((123)\otimes_H\mathrm{id}_M)\mu(d_P(z)\otimes h(x,y))\bigr] \\
 &\quad - \bigl[\mu(x\otimes h(d_P(y),z)) - h((\mathrm{id}_{H^{\otimes 2}}\otimes_H d_P)(x*d_P(y)),z) + h(x,d_P(y)*z) \\
 &- ((123)\otimes_H\mathrm{id}_M)\mu(z\otimes h(x,d_P(y)))\bigr]= 0,
\end{align*}
since $h$ satisfies the pseudo-Harrison condition, and the remaining terms vanish.

On the other hand, the map $B_{(d_M,d_P)}$ is pseudo-skew-symmetric and also we have
\begin{align*}
 &\rho(x\otimes B_{(d_M,d_P)}(y,z)) + \text{c.p.} + B_{(d_M,d_P)}(x,[y*z]) + \text{c.p.} \\
 &= \rho\bigl(x\otimes [(\mathrm{id}_{H^{\otimes 2}}\otimes_H d_M)B(y,z) - B(d_P(y),z) - B(y,d_P(z))]\bigr) + \text{c.p.} \\
 &\quad + [(\mathrm{id}_{H^{\otimes 2}}\otimes_H d_M)B(x,[y*z]) - B(d_P(x),[y*z]) - (\sigma_{12}\otimes_H\mathrm{id}_M)B(x,(\mathrm{id}_{H^{\otimes 2}}\otimes_H d_P)[y,z])] + \text{c.p.} \\
 &= (\mathrm{id}_{H^{\otimes 2}}\otimes_H d_M)\bigl[\rho(x\otimes B(y,z)) + \text{c.p.} + B(x,[y*z]) + \text{c.p.}\bigr] \\
 &\quad - \bigl[\rho(d_P(x)\otimes B(y,z)) + \text{c.p.} + B(d_P(x),[y*z]) + \text{c.p.}\bigr] \\
 &\quad - \bigl[\rho(x\otimes B(y,d_P(z))) + \text{c.p.} + B(x,(\mathrm{id}_{H^{\otimes 2}}\otimes_H d_P)[y,d_P(z)]) + \text{c.p.}\bigr] \\
 &\quad - \bigl[\rho(x\otimes B(d_P(y),z)) + \text{c.p.} + B(x,(\mathrm{id}_{H^{\otimes 2}}\otimes_H d_P)[d_P(y),z]) + \text{c.p.}\bigr] \\
 &= 0 
 .
\end{align*}
Here c.p. stands for the cyclic permutations of the inputs $x, y, z$ with proper permutations of coefficients in $H^{\otimes 3}.$  Finally, we also have
\begin{align*}
 &\rho(x\otimes h_{(d_M,d_P)}(y,z)) - h_{(d_M,d_P)}([x*y],z) - (\sigma_{12}\otimes_H\mathrm{id}_M)h_{(d_M,d_P)}(y,[x*z]) + B_{(d_M,d_P)}(x,y*z) \\
 &\quad - (\sigma_{12}\otimes_H\mathrm{id}_M)\mu(y\otimes B_{(d_M,d_P)}(x,z)) - ((123)\otimes_H\mathrm{id})\mu(z\otimes B_{(d_M,d_P)}(x,y)) \\
 &= \rho\bigl(x\otimes [(\mathrm{id}_{H^{\otimes 2}}\otimes_H d_M)h(y,z) - h(d_P(y),z) - h(y,d_P(z))]\bigr) \\
 &\quad - [(\mathrm{id}_{H^{\otimes 2}}\otimes_H d_M)h([x*y],z) - h((\mathrm{id}_{H^{\otimes 2}}\otimes_H d_P)[x*y],z) - h([x*y],d_P(z))] \\
 &\quad - (\sigma_{12}\otimes_H\mathrm{id}_M)\bigl[(\mathrm{id}_{H^{\otimes 2}}\otimes_H d_M)h(y,[x*z]) - h(d_P(y),[x*z]) - (\sigma_{12}\otimes_H\mathrm{id}_M)h(y,(\mathrm{id}_{H^{\otimes 2}}\otimes_H d_P)[x*z])\bigr] \\
 &\quad + [(\mathrm{id}_{H^{\otimes 2}}\otimes_H d_M)B(x,y*z) - B(d_P(x),y*z) - B(x,(\mathrm{id}_{H^{\otimes 2}}\otimes_H d_P)(y*z))] \\
 &\quad - (\sigma_{12}\otimes_H\mathrm{id}_M)\mu\bigl(y\otimes [(\mathrm{id}_{H^{\otimes 2}}\otimes_H d_M)B(x,z) - B(d_P(x),z) - B(x,d_P(z))]\bigr) \\
 &\quad - ((123)\otimes_H\mathrm{id})\mu\bigl(z\otimes [(\mathrm{id}_{H^{\otimes 2}}\otimes_H d_M)B(x,y) - B(d_P(x),y) - (\sigma_{12}\otimes_H\mathrm{id}_M)B(x,d_P(y))]\bigr) \\
 &= 0.
\end{align*}
The above expression vanishes by using Eqs. \eqref{eq:der-compat1}--\eqref{eq:der-compat2}, the derivation property of $d_P$, and the pseudo-Leibniz identity for $(h, B)$. This shows that the pair $(h_{(d_M,d_P)}, B_{(d_M,d_P)})$ satisfies all the pseudo-cocycle identities. Hence, it is a Poisson pseudo $2$-cocycle.

(ii) Since $(h, B)$ and $(h', B')$ are cohomologous Poisson pseudo $2$-cocycles, there exists an $H$-linear map $\varphi: P \to M$ such that the coboundary identities hold. Hence we have
\begin{align*}
 &h_{(d_M,d_P)}(x,y) - h'_{(d_M,d_P)}(x,y) \\
 &= (\mathrm{id}_{H^{\otimes 2}}\otimes_H d_M)(h(x,y) - h'(x,y)) - (h - h')(d_P(x),y) - (h - h')(x,d_P(y)) \\
 &= (\mathrm{id}_{H^{\otimes 2}}\otimes_H d_M)\bigl[\mu(x\otimes \varphi(y)) - (\mathrm{id}_{H^{\otimes 2}}\otimes_H\varphi)(x*y) + (\sigma_{12}\otimes_H\mathrm{id}_M)\mu(y\otimes \varphi(x))\bigr] \\
 &\quad - \bigl[\mu(d_P(x)\otimes \varphi(y)) - (\mathrm{id}_{H^{\otimes 2}}\otimes_H\varphi)(d_P(x)*y) + (\sigma_{12}\otimes_H\mathrm{id}_M)\mu(y\otimes \varphi(d_P(x)))\bigr] \\
 &\quad - \bigl[\mu(x\otimes \varphi(d_P(y))) - (\mathrm{id}_{H^{\otimes 2}}\otimes_H\varphi)(x*d_P(y)) + (\sigma_{12}\otimes_H\mathrm{id}_M)\mu(d_P(y)\otimes \varphi(x))\bigr] \\
 &= \mu(x\otimes (d_M\circ\varphi - \varphi\circ d_P)(y)) - (\mathrm{id}_{H^{\otimes 2}}\otimes_H (d_M\circ\varphi - \varphi\circ d_P))(x*y) \\&\quad+ (\sigma_{12}\otimes_H\mathrm{id}_M)\mu(y\otimes (d_M\circ\varphi - \varphi\circ d_P)(x)),
\end{align*}
Similarly, using Eq. \eqref{eq:der-compat2},
\begin{align*}
 &B_{(d_M,d_P)}(x,y) - B'_{(d_M,d_P)}(x,y) \\
 &= \rho(x\otimes (d_M\circ\varphi - \varphi\circ d_P)(y)) - (\mathrm{id}_{H^{\otimes 2}}\otimes_H (d_M\circ\varphi - \varphi\circ d_P))([x*y])\\
 &\quad - (\sigma_{12}\otimes_H\mathrm{id}_M)\rho(y\otimes (d_M\circ\varphi - \varphi\circ d_P)(x)).
\end{align*}
This shows that the Poisson pseudo $2$-cocycles $(h_{(d_M,d_P)}, B_{(d_M,d_P)})$ and $(h'_{(d_M,d_P)}, B'_{(d_M,d_P)})$ are cohomologous via the map $d_M\circ\varphi - \varphi\circ d_P$. This completes the proof.
\end{proof}
By Proposition~\ref{prop:cocycle-der-action}, there is a well-defined map
\[
 \Theta: \mathcal{D}_{\mu,\rho} \longrightarrow \mathrm{End}\bigl(H^2_{\mathrm{FGV}}(P, M)_{\mathrm{pseudo}}\bigr)
\]
given by $\Theta(d_M, d_P)[(h, B)] := [(h_{(d_M,d_P)}, B_{(d_M,d_P)})]$, for any $(d_M, d_P) \in \mathcal{D}_{\mu,\rho}$ and $[(h, B)] \in H^2_{\mathrm{FGV}}(P,$ $ M)_{\mathrm{pseudo}}$. For a fixed section $s$, let the given abelian extension produce the Poisson pseudo $2$-cocycle $(h, B)$. Then we define a map
\[
 \mathcal{W}^{\mathrm{der}}: \mathcal{D}_{\mu,\rho} \longrightarrow H^2_{\mathrm{FGV}}(P, M)_{\mathrm{pseudo}}
\]
by
\[
 \mathcal{W}^{\mathrm{der}}(d_M, d_P) := \Theta(d_M, d_P)[(h, B)] = [(h_{(d_M,d_P)}, B_{(d_M,d_P)})],
\]
for $(d_M, d_P) \in \mathcal{D}_{\mu,\rho}$. The map $\mathcal{W}^{\mathrm{der}}$ defined above is called the Wells map in the context of Poisson derivations. It follows from Proposition~\ref{prop:cocycle-der-action}(ii) that this Wells map is independent of the choice of the section $s$. We are now ready to prove the main result of this section.
 \begin{theorem}\label{thm:inducibility-der}
Let \eqref{eq:abelian-ext-sec5} be an abelian extension of the Poisson $H$-pseudoalgebra $(P,\ast,[\cdot\ast\cdot])$ by a representation $(M,\mu,\rho)$. A pair $(d_M,d_P)\in\mathrm{PDer}(M)\times\mathrm{PDer}(P)$ is inducible if and only if $(d_M,d_P)\in\mathcal{D}_{\mu,\rho}$ and $\mathcal{W}^{\mathrm{der}}(d_M,d_P) = 0$.
\end{theorem}
\begin{proof}
($\Rightarrow$) Let $(d_M, d_P)$ be an inducible pair of Poisson $H$-derivations. Then there exists $d \in \mathrm{PDer}_M(E)$ such that $d|_M = d_M$ and $p \circ d \circ s = d_P$, where $s$ is any section. Further, we have seen in Proposition~\ref{prop:necessary-der} that $(d_M, d_P) \in \mathcal{D}_{\mu,\rho}$. Depending on a fixed section $s$, let the given abelian extension produce the Poisson pseudo $2$-cocycle $(h_0, B_0)$. Then we have
\begin{align*}
h_{(d_M,d_P)}(x,y)
&= (\mathrm{id}_{H^{\otimes 2}}\otimes_H d_M)(h_0(x,y)) - h_0(d_P(x),y) - h_0(x,d_P(y)) \\
&= (\mathrm{id}_{H^{\otimes 2}}\otimes_H d)\big(s(x)*_E s(y) - (\mathrm{id}_{H^{\otimes 2}}\otimes_H s)(x*y)\big) \\
&\quad - s(d_P(x))*_E s(y) + (\mathrm{id}_{H^{\otimes 2}}\otimes_H s)(d_P(x)*y) \\
&\quad - \big(s(x)*_E s(d_P(y))\big) + (\mathrm{id}_{H^{\otimes 2}}\otimes_H s)(x*d_P(y)) \\
&= s(x)*_E d(s(y)) + d(s(x))*_E s(y) - (\mathrm{id}_{H^{\otimes 2}}\otimes_H (d\circ s))(x*y) \\
&\quad - s(d_P(x))*_E s(y) - \big(s(x)*_E s(d_P(y))\big) + (\mathrm{id}_{H^{\otimes 2}}\otimes_H (s\circ d_P))(x*y) \\
&\quad (\text{since } d_M = d|_M \text{ and } d, d_P \text{ are derivations}) \\
&= \mu(x\otimes (d\circ s - s\circ d_P)(y)) - (\mathrm{id}_{H^{\otimes 2}}\otimes_H (d\circ s - s\circ d_P))(x*y) \\
&\quad + (\sigma_{12}\otimes_H\mathrm{id}_M)\mu(y\otimes (d\circ s - s\circ d_P)(x)).
\end{align*}
Defining $\xi := d\circ s - s\circ d_P \in \mathrm{Hom}_H(P, M)$, this becomes
\[
h_{(d_M,d_P)}(x,y) = \mu(x\otimes\xi(y)) - (\mathrm{id}_{H^{\otimes 2}}\otimes_H \xi)(x*y) + (\sigma_{12}\otimes_H\mathrm{id}_M)\mu(y\otimes\xi(x)).
\]
Similarly, $B_{(d_M,d_P)}(x,y) = \rho(x\otimes\xi(y)) - (\mathrm{id}_{H^{\otimes 2}}\otimes_H \xi)([x*y]) - (\sigma_{12}\otimes_H\mathrm{id}_M)\rho(y\otimes\xi(x))$ for all $x, y \in P$. This shows that the Poisson pseudo $2$-cocycle $(h_{(d_M,d_P)}, B_{(d_M,d_P)})$ is cohomologous to the null Poisson pseudo $2$-cocycle $(0,0)$. Hence $\mathcal{W}^{\mathrm{der}}(d_M, d_P) = \big[(h_{(d_M,d_P)}, B_{(d_M,d_P)})\big] = 0$.

($\Leftarrow$) Conversely, assume that $(d_M, d_P) \in \mathcal{D}_{\mu,\rho}$ and $\mathcal{W}^{\mathrm{der}}(d_M, d_P) = 0$. Fixing a section $s$, let the given abelian extension produce the Poisson pseudo $2$-cocycle $(h_0, B_0)$. Since $\mathcal{W}^{\mathrm{der}}(d_M, d_P) = 0$, the Poisson pseudo $2$-cocycle $(h_{(d_M,d_P)}, B_{(d_M,d_P)})$ is cohomologous to $(0,0)$. That is, there exists an $H$-linear map $\varphi \in \mathrm{Hom}_H(P, M)$ such that
\begin{align}
&(\mathrm{id}_{H^{\otimes 2}}\otimes_H d_M)(h_0(x,y)) - h_0(d_P(x),y) - h_0(x,d_P(y))\nonumber \\&\quad= \mu(x\otimes\varphi(y)) - (\mathrm{id}_{H^{\otimes 2}}\otimes_H \varphi)(x*y) + (\sigma_{12}\otimes_H\mathrm{id}_M)\mu(y\otimes\varphi(x)), \label{eq:cobdy-h}\\
&(\mathrm{id}_{H^{\otimes 2}}\otimes_H d_M)(B_0(x,y)) - B_0(d_P(x),y) - B_0(x,d_P(y)) \nonumber\\&\quad= \rho(x\otimes\varphi(y)) - (\mathrm{id}_{H^{\otimes 2}}\otimes_H \varphi)([x*y]) - (\sigma_{12}\otimes_H\mathrm{id}_M)\rho(y\otimes\varphi(x)), \label{eq:cobdy-B}
\end{align}
for all $x, y \in P$. We now define an $H$-linear map $d \colon E \to E$ by
\begin{equation}\label{eq:d-def-final}
d(s(x) + u) = s(d_P(x)) + d_M(u) + \varphi(x), \quad \text{for } x \in P,\; u \in M.
\end{equation}
Since $d$ is $H$-linear, it extends to $\mathrm{id}_{H^{\otimes 2}} \otimes_H d \colon H^{\otimes 2} \otimes_H E \to H^{\otimes 2} \otimes_H E$. For any $e = s(x) + u$ and $e' = s(y) + v$ in $E$, the pseudo-product is
\[
e *_E e' = (\mathrm{id}_{H^{\otimes 2}} \otimes_H s)(x*y) + h_0(x,y) + \mu(x\otimes v) + (\sigma_{12}\otimes_H\mathrm{id}_M)\mu(y\otimes u),
\]
which lies in $H^{\otimes 2} \otimes_H E$. Applying $\mathrm{id}_{H^{\otimes 2}} \otimes_H d$ term by term, we obtain:
\begin{align*}
&(\mathrm{id}_{H^{\otimes 2}} \otimes_H d)(e *_E e') \\
&= (\mathrm{id}_{H^{\otimes 2}} \otimes_H (s \circ d_P))(x*y) + (\mathrm{id}_{H^{\otimes 2}} \otimes_H \varphi)(x*y) \\
&\quad + (\mathrm{id}_{H^{\otimes 2}} \otimes_H d_M)h_0(x,y) \\
&\quad + (\mathrm{id}_{H^{\otimes 2}} \otimes_H d_M)\mu(x\otimes v) \\
&\quad + (\sigma_{12}\otimes_H\mathrm{id}_M)(\mathrm{id}_{H^{\otimes 2}} \otimes_H d_M)\mu(y\otimes u) .
\end{align*}
For the first term, we use the derivation property of $d_P$ and the cocycle definition of $h_0$:
\begin{align*}
(\mathrm{id}_{H^{\otimes 2}} \otimes_H s)(\mathrm{id}_{H^{\otimes 2}} \otimes_H d_P)(x*y)
&= (\mathrm{id}_{H^{\otimes 2}} \otimes_H s)\big(d_P(x)*y + (x*d_P(y))\big) \\
&= s(d_P(x))*_E s(y) - h_0(d_P(x),y) \\
&\quad + \big(s(x)*_E s(d_P(y)) - h_0(x,d_P(y))\big).
\end{align*}
Substituting this back and applying the coboundary identity \eqref{eq:cobdy-h} to replace $(\mathrm{id}_{H^{\otimes 2}} \otimes_H d_M)h_0(x,y)$, the terms $\pm h_0(d_P(x),y)$, $\pm h_0(x,d_P(y))$, and $\pm (\mathrm{id}_{H^{\otimes 2}} \otimes_H \varphi)(x*y)$ cancel. We are left with:
\begin{align*}
(\mathrm{id}_{H^{\otimes 2}} \otimes_H d)(e *_E e')
&= s(d_P(x))*_E s(y) + \big(s(x)*_E s(d_P(y))\big) \\
&\quad + \mu(x\otimes\varphi(y)) + (\sigma_{12}\otimes_H\mathrm{id}_M)\mu(y\otimes\varphi(x)) \\
&\qquad + (\mathrm{id}_{H^{\otimes 2}} \otimes_H d_M)\mu(x\otimes v) + (\sigma_{12} \otimes_H d_M)\mu(y\otimes u) .
\end{align*}
Now applying Eq. \eqref{eq:der-compat1} to expand $(\mathrm{id}_{H^{\otimes 2}} \otimes_H d_M)\mu(x\otimes v) = \mu(d_P(x)\otimes v) + \mu(x\otimes d_M(v))$ and $(\mathrm{id}_{H^{\otimes 2}} \otimes_H d_M)\mu(y\otimes u) = \mu(d_P(y)\otimes u) + \mu(y\otimes d_M(u))$, this becomes:
\begin{align}
(\mathrm{id}_{H^{\otimes 2}} \otimes_H d)(e *_E e')
&= s(d_P(x))*_E s(y) + \big(s(x)*_E s(d_P(y))\big) \nonumber\\
&\quad + \mu(d_P(x)\otimes v) + (\sigma_{12}\otimes_H\mathrm{id}_M)\mu(y\otimes d_M(u)) + (\sigma_{12}\otimes_H\mathrm{id}_M)\mu(y\otimes\varphi(x)) \nonumber\\
&\qquad + \mu(x\otimes d_M(v)) + \mu(x\otimes\varphi(y)) + (\sigma_{12}\otimes_H\mathrm{id}_M)\mu(d_P(y)\otimes u) . \label{eq:LHS-der}
\end{align}

On the other hand, from Eq. \eqref{eq:d-def-final} we have $d(e) = s(d_P(x)) + d_M(u) + \varphi(x)$ and $d(e') = s(d_P(y)) + d_M(v) + \varphi(y)$. Computing the pseudo-Leibniz expression directly:
\begin{align*}
d(e)*_E e'
&= \big(s(d_P(x)) + d_M(u) + \varphi(x)\big)*_E \big(s(y) + v\big) \\
&= s(d_P(x))*_E s(y) + \mu(d_P(x)\otimes v) + (\sigma_{12}\otimes_H\mathrm{id}_M)\mu(y\otimes d_M(u)) + (\sigma_{12}\otimes_H\mathrm{id}_M)\mu(y\otimes\varphi(x)),
\end{align*}
and
\begin{align*}
(e*_E d(e'))
&= \Big[\big(s(x) + u\big)*_E \big(s(d_P(y)) + d_M(v) + \varphi(y)\big)\Big] \\
&= \big(s(x)*_E s(d_P(y))\big)  + \mu(x\otimes d_M(v)) + \mu(x\otimes\varphi(y)) + (\sigma_{12}\otimes_H\mathrm{id}_M)\mu(d_P(y)\otimes u).
\end{align*}
Adding these two expressions yields exactly the right-hand side of Eq. \eqref{eq:LHS-der}. Thus,
\[
(\mathrm{id}_{H^{\otimes 2}} \otimes_H d)(e *_E e')= d(e)*_E e'+ (\sigma_{12}\otimes_H\mathrm{id}_E)(e*_E d(e')).
\]
Similarly, using Eqs. \eqref{eq:der-compat2} and \eqref{eq:cobdy-B}, we obtain
\[
(\mathrm{id}_{H^{\otimes 2}} \otimes_H d)([e*_E e']) = [d(e)*_E e'] +(\sigma_{12}\otimes_H\mathrm{id}_E)[e*_E d(e')].
\]
This shows that $d$ is a Poisson $H$-derivation on $E$. Furthermore, it follows from Eq. \eqref{eq:d-def-final} that $d(M) \subseteq M$ with $d|_M = d_M$, and $p\circ d\circ s = d_P$. Hence $d \in \mathrm{PDer}_M(E)$ and $\eta(d) = (d|_M, p\circ d\circ s) = (d_M, d_P)$, which shows that the pair $(d_M, d_P)$ is inducible.
\end{proof}

\begin{theorem}[Wells exact sequence for derivations]
\label{thm:Wells-exact-der}
Let $0\to M\xrightarrow{i} E\xrightarrow{p} P\to 0$ be an abelian
extension of the Poisson $H$-pseudoalgebra $(P,\ast,[\cdot\ast\cdot])$
by a representation $(M,\mu,\rho)$. Then there is an exact
sequence of $\mathbf{k}$-vector spaces
\begin{equation}\label{eq:Wells-seq-der}
 0 \longrightarrow \mathrm{PDer}(P,M)
 \xrightarrow{\;\iota\;} \mathrm{PDer}_M(E)
 \xrightarrow{\;\eta\;} \mathcal{D}_{\mu,\rho}
 \xrightarrow{\;\mathcal{W}^{\mathrm{der}}\;}
 H^2_{\mathrm{FGV}}(P,M).
\end{equation}
\end{theorem}

\begin{proof}

The map $\iota$ is injective, and hence the sequence is exact at the first place. Next, we take an element $d \in \ker(\eta)$. Thus, $\eta(d) = (d|_M, \overline{d}) = (0, 0)$, which means that $d|_M = 0$ and $\overline{d} = 0$, where $s$ is any arbitrary but fixed section. For any $x \in P$, we observe that $d(s(x)) \in \ker(p) = \mathrm{im}(i) \cong M$. We now define an $H$-linear map $D \colon P \to M$ by $D(x) := d(s(x))$, for $x \in P$. Then for any $x, y \in P$,
\begin{align*}
 (\mathrm{id}_{H^{\otimes 2}}\otimes_H D)(x\ast y)
 &= (\mathrm{id}_{H^{\otimes 2}}\otimes_H d)((\mathrm{id}_{H^{\otimes 2}}\otimes_H s)(x\ast y))
 = (\mathrm{id}_{H^{\otimes 2}}\otimes_H d)(s(x)\ast_E s(y) - h_0(x,y))\\
&= d(s(x))\ast_E s(y)+ (\sigma_{12}\otimes_H\mathrm{id}_E) \bigl(s(x)\ast_E d(s(y))\bigr)
  - (\mathrm{id}_{H^{\otimes 2}}\otimes_H d)(h_0(x,y))\\
 &\overbrace{=}^{d|_M = 0,\text{ so }(\mathrm{id}_{H^{\otimes 2}}\otimes_H D)(h_0(x,y))=0} \mu(x\otimes D(y))
 + (\sigma_{12}\otimes_H\mathrm{id}_M)\mu(y\otimes D(x)),
\end{align*}
using $d(s(x))\ast_E s(y) = D(x)\ast_E s(y) = \mu(x\otimes D(y))$
(since $D(x)\in H^{\otimes 2}\otimes_H M$ and $p(s(y))=y$).
Similarly $(\mathrm{id}_{H^{\otimes 2}}\otimes_H D)([x\ast y]) = \rho(x\otimes D(y)) -
(\sigma_{12}\otimes_H\mathrm{id}_M)\rho(y\otimes D(x))$. So
$D\in\mathrm{PDer}(P,M)$.
Finally, for any $e = s(x) + u \in E$ (where $x \in P$ and $u \in M$), we have
\[
d(e) = d(s(x) + u) = d(s(x)) + d(u) = D(x) + 0 = D(x).
\]
On the other hand, $\iota(D)(e) = D(p(e)) = D(x)$. Thus $d(e) = \iota(D)(e)$, which in turn implies that $d \in \mathrm{im}(\iota)$. Hence $\ker(\eta) \subseteq \mathrm{im}(\iota)$. Conversely, if $D \in \mathrm{PDer}(P, M)$, then $\eta(\iota(D)) = (\iota(D)|_M, \overline{\iota(D)}) = (0, 0)$ follows directly from the definition of $\iota(D)$. Thus, we obtain that $\mathrm{im}(\iota) \subseteq \ker(\eta)$, and hence the sequence \eqref{eq:Wells-seq-der} is exact in the second place.

Finally, to show that the sequence is exact in the third place, we begin with an element $(d_M, d_P) \in \ker(\mathcal{W}^{\mathrm{der}})$. Then it follows from Theorem~\ref{thm:inducibility-der} that the pair $(d_M, d_P)$ is inducible and hence it lies in the image of $\eta$. Conversely, if $(d_M, d_P) \in \mathrm{im}(\eta)$, then it is inducible and thus $\mathcal{W}^{\mathrm{der}}(d_M, d_P) = 0$. This shows that $\ker(\mathcal{W}^{\mathrm{der}}) = \mathrm{im}(\eta)$. This completes the proof.
\end{proof}

\subsection*{Split extensions}

When the abelian extension \eqref{eq:abelian-ext-sec5} is split,
the Wells map $\mathcal{W}^{\mathrm{der}}$ vanishes identically, i.e., the cocycle $(h_0,B_0) = (0,0)$. Hence, in this case, the exact sequence
\eqref{eq:Wells-seq-der} becomes the short exact sequence:
\begin{equation}\label{eq:split-seq-der}
 0 \longrightarrow \mathrm{PDer}(P,M)
 \xrightarrow{\;\iota\;} \mathrm{PDer}_M(E)
 \xrightarrow{\;\eta\;} \mathcal{D}_{\mu,\rho}
 \longrightarrow 0.
\end{equation}

\begin{corollary}\label{cor:split-der}
If the abelian extension \eqref{eq:abelian-ext-sec5} splits,
i.e., $E\cong P\ltimes M$ as Poisson $H$-pseudoalgebras, then
the short exact sequence \eqref{eq:split-seq-der} is a split short exact sequence of Lie algebras. Thus, we obtain the following isomorphism of Lie algebras:
\[
 \mathrm{PDer}_M(E) = \mathrm{PDer}_M(P\ltimes M)
 \cong \mathcal{D}_{\mu,\rho} \ltimes \mathrm{PDer}(P,M).
\]
\end{corollary}

\begin{proof}
For any $(d_M, d_P) \in \mathcal{D}_{\mu,\rho}$, we define a map $d_{(d_M,d_P)} \colon E \to E$ by
\[
 d_{(d_M,d_P)}(s(x) + v) := s(d_P(x)) + d_M(v),
 \quad \text{for } s(x) + v \in E \quad x \in P, v \in M.
\]
It is not hard to see that $d_{(d_M,d_P)} \in \mathrm{PDer}_M(E)$; indeed, the derivation property follows directly from the fact that $d_P$ and $d_M$ are derivations and Eqs. \eqref{eq:der-compat1}, \eqref{eq:der-compat2} hold. Hence there is a map $t \colon \mathcal{D}_{\mu,\rho} \to \mathrm{PDer}_M(E)$ given by $t(d_M, d_P) := d_{(d_M,d_P)}$, for $(d_M, d_P) \in \mathcal{D}_{\mu,\rho}$. The map $t$ is indeed a Lie algebra homomorphism and additionally satisfies $\eta \circ t = \mathrm{id}_{\mathcal{D}_{\mu,\rho}}$. As a result, we get that \eqref{eq:split-seq-der} is a split short exact sequence of Lie algebras, which yields the stated isomorphism.
\end{proof}
\begin{remark}\label{rem:der-classical-recovery}
When $H = \mathbf{k}$, all pseudo-operations reduce to their
classical counterparts:
\begin{enumerate}
 \item $\mathrm{PDer}(P,M)$ reduces to the classical space
 $\mathrm{Der}(P,V)$ of Poisson derivations,
 \item $\mathcal{D}_{\mu,\rho}$ reduces to the classical
 $\mathcal{D}_{\mu,\rho}$ of \cite[Section 4]{DMS2025},
 \item The Wells exact sequence \eqref{eq:Wells-seq-der}
 reduces to \cite[ Eq. (17)]{DMS2025}.
\end{enumerate}
The split case isomorphism $\mathrm{Der}_V(P\ltimes V)\cong
\mathcal{D}_{\mu,\rho}\ltimes\mathrm{Der}(P,V)$ of
\cite[Section 4]{DMS2025} is recovered as
Corollary~\ref{cor:split-der} above.
\end{remark}

\section*{Declarations}
\subsection*{Acknowledgments}
 S. Asif is supported by the High-level Talent Research Start-up Project Funding of Henan Academy of Sciences ( No. 241819105). Z. Wu is sponsored by NNSFC (No.12471038, No.12171129) and ZJNNF(No.Z25A010006). 
 AI-assisted tools, including Qwen and Claude, were used to improve the language and clarity of the manuscript. The authors reviewed and edited all AI-assisted output and take full responsibility for the content of the manuscript.
 \subsection*{Data availability} No datasets were generated or analyzed during the current study.
\subsection*{Author contribution} All the authors contributed equally to this work.
\subsection*{Conflict of interest/Competing interests}The authors declare that they have no conflict of interest and competing interests.

\end{document}